\documentclass{amsart}

\usepackage[margin=1in,marginparwidth=0.8in,marginparsep=0.08in]{geometry}
\usepackage{amsmath,amssymb}
\usepackage{booktabs}
\usepackage{array}
\usepackage{url}
\usepackage{placeins}
\usepackage{graphicx}
\usepackage{xcolor}
\usepackage[hidelinks]{hyperref}

\newtheorem{lemma}{Lemma}[section]
\newtheorem{proposition}[lemma]{Proposition}

\newtheorem{question}{Question}
\theoremstyle{definition}
\newtheorem{definition}[lemma]{Definition}
\theoremstyle{remark}
\newtheorem{remark}[lemma]{Remark}

\numberwithin{equation}{section}

\newcommand{\Z}{\mathbb{Z}}

\newcommand{\R}{\mathbb{R}}
\newcommand{\T}{\mathbb{T}}

\title[The summand torus and two growth regimes]{The summand torus and two growth regimes\\ of Ulam-type sequences}
\author{Andrei Shostka}
\address{Independent Researcher, Novi Sad, Serbia. ORCID 0009-0005-3524-6136}
\email{a.d.shostka@gmail.com}


\date{4 December 2026; second version, 6 December 2026; third version, 7 December 2026; fourth version, 7 December 2026; fifth version, 8 December 2026}

\begin{document}

\begin{abstract}
Ulam's rule adds an integer to a sequence when it is a sum of two distinct earlier terms in exactly one way. From $\{1,2\}$ the sequence grows linearly as far as it has been computed: its density stays near $0.074$ up to $10^{12}$. No proof is known, and nobody knows why. A simple count says the opposite: the density should decrease. We found initial sets from which the density does decrease. They are thick random sets: each integer of $[1,L]$ is kept with a fixed probability. Twenty-three of sixty-four such sequences decrease, all along one curve. Wunderlich's 1971 model, which is the count written as a recursion, follows the same curve. Then we put an arrangement in on purpose. We chose a frequency $\theta_0$ and placed each integer $n$ on a circle by the fractional part of $n\theta_0$. We kept more of the integers near the point $\frac12$, opposite zero, and fewer near zero. After a strong tilt of this kind the density levelled off in all forty-two sequences, at the heights computed, and the strongest Fourier frequency of each lay within $1/L$ of $\theta_0$. Tilted the other way, one of forty-two did the same; twenty-three decreased, and eighteen kept a positive density at other frequencies. The model, run from twenty-four of the tilted sets, levels off when the tilt is opposite zero and decreases when it is towards zero. The sequence from $\{1,2\}$ shows such a frequency of its own, and we read it and the linear growth as one phenomenon. The summand torus, which I propose and on which each representation is a point, shows why such an arrangement can keep the density from falling. If nearly all the terms sit on an arc that contains no sum of two of its points, every sum that gives an integer of the arc uses a term outside it. This is a heuristic, not a proof. Short initial sets behave differently. We took $120$ random sets of twenty or twenty-six numbers, declared as terms. From all of them the sequence grows linearly, as far as computed. The model levels off from the $26$ terms of $U(1,2)$ below $100$, with its strongest frequency $1.2\cdot10^{-5}$ from the sequence's; from forty-nine of sixty random sets of $26$ it decreases. In these runs, with a start of only twenty to twenty-six numbers, where those numbers stand decides whether the model follows the sequence, not whether the sequence grows linearly. We prove the lemma on such arcs, a two-frequency analogue, an elementary case in which the lower density is positive, and a density bound for initial sets that contain a run $1,\dots,r$. We do not prove that the density from any initial set of two or more elements tends to zero, nor that $U(1,2)$ has positive density.
\end{abstract}

\maketitle

\section{Introduction}\label{sec:intro}

\subsection{The rule and the question}\label{sec:question}
Let $B$ be a finite set of positive integers, the \emph{initial set} (Wunderlich's ``starting set'' \cite[p.~217]{W71b}). The $1$-additive sequence $U(B)$ contains every element of $B$ and no other integer up to $\max B$, and an integer $n>\max B$ belongs to $U(B)$ when it has exactly one representation $n=x+y$ with $x<y$ both elements of $U(B)$; such $x,y$ are smaller than $n$. Ulam posed the sequence from $\{1,2\}$ \cite[p.~ix]{Ulam1964}; Wunderlich defined it for an arbitrary finite initial set \cite[p.~254]{W71a}; Queneau \cite[\S5.2]{Queneau1972} also defines it, and Ross's thesis has non-greedy and random variants \cite[Definitions~7.1, 8.4, 8.5]{Ross}. Replacing `exactly one' by `exactly $s$' gives the $s$-additive sequences of Queneau \cite{Queneau1972} and Finch \cite{Finch1991}. We write $U(a,b)$ for $U(\{a,b\})$. The \emph{density by doubling} of a set $A$ of positive integers at height $N$ is $|A\cap(N,2N]|/N$; its \emph{upper density} is $\limsup_{N\to\infty}|A\cap[1,N]|/N$, and its \emph{upper Banach density}, used only in Section~\ref{sec:runs}, is $\limsup_{H\to\infty}\max_{x\ge0}|A\cap(x,x+H]|/H$. The question of this note, stated next, was put to me by a reader of my earlier note \cite{HF}.

The classical sequence $U(1,2)$ appears to have positive density: Gibbs and McCranie estimate it as $0.073979$ from their count of the Ulam numbers below $10^{12}$ \cite[p.~1 and Table~1]{GM}, and they write that ``whether or not the density is greater than zero is unsolved. Ulam proposed this question of density as a key problem about the sequence'' \cite[p.~1]{GM}. %
Wunderlich observed that ``the asymptotic density of the sequence seems to bear very little relationship to the density of the starting set'' \cite[p.~217]{W71b}. %
The best lower bound on the number of terms of $U(1,2)$ up to $N$ that we know of is far from linear: its $n$-th term is at most $e^{C\sqrt n}$ \cite[Theorem~1.1]{Kr}, so that it has at least of the order of $(\log N)^2$ terms up to $N$. Why the sequence grows linearly at all is open.

Steinerberger found that the terms of $U(1,2)$, reduced modulo $2\pi/\alpha$ for one real $\alpha\approx2.5714474995$, are far from equidistributed: ``$\cos(2.5714474995\,a_n)<0$ for all $a_n\notin\{2,3,47,69\}$'' among the first $10^7$ terms \cite{St}. %
In the normalisation used here, the \emph{phase} of an integer $n$ at a frequency $\theta$ is $\{n\theta\}=n\theta\bmod1$, a point of the circle $\T=\R/\Z$. Steinerberger's frequency is $\theta=\alpha/2\pi$, and his negative cosine is a phase in the half circle $(\frac14,\frac34)$. For $U(1,2)$ the computed terms have their phase in the middle third $(\frac13,\frac23)$, all but a thin set (observed; \cite{St}, \cite{Gibbs}, \cite{GM}). The terms outside it are called outliers \cite{Gibbs}, \cite[p.~3]{GM}, and their set is still growing at the heights computed (Section~\ref{sec:classical}). Our earlier note proves the half of the picture that holds in general. Take any sequence of the rule `exactly $s$', from any finite initial set, with positive upper density $d$. Then there is a nonzero frequency $\theta$ at which the mean of $\cos(2\pi m\theta)$ over its terms $m\le N$ is at most $-t$, for every $t<d/(1-d)$ and infinitely many $N$ \cite[Theorem~1 and Corollary~1.1]{HF}. It says nothing about sets of density zero. Why the density should be positive is the question of this note.

\subsection{Results}\label{sec:answer}
\emph{Two words, as this introduction uses them.} A sequence, or the model, \emph{levels off} when its density by doubling falls by less than a tenth over the last doubling computed; we also say that it keeps a positive density. It \emph{takes} a frequency $\theta_0$ when the strongest frequency of that doubling lies within $1/L$ of $\theta_0$, where $[1,L]$ is the interval of the initial set, with a strength more than three times the largest of five shuffled controls of the same count. Sections~\ref{sec:planted} and~\ref{sec:first} give the full tests, and Table~\ref{tab:regimes} applies a stricter one to the first word. Every count below is at the sizes and heights computed, which the sections name.

\emph{Why the density should decrease.} A simple count says that it should. A set of density $d$ up to $n$ offers each integer about $d^2n/2$ representations by two of its elements. Unless the elements avoid one another's sums, exactly one representation is then rare. So the density must fall until $d^2n$ grows no faster than $\ln n$. This is a heuristic (Section~\ref{sec:torus}). Wunderlich made the count a model, with two functions: ``p(k) which is the probability that k is in U and s(k) which is the expected number of ways that k can be expressed as a sum of distinct elements of U'' \cite[p.~249]{W71a}. He wrote the recursion
\begin{equation}\label{eq:wrec}
s(n)=\sum_{k=1}^{\lfloor (n-1)/2\rfloor}p(k)\,p(n-k),\qquad p(n)=s(n)\,e^{-s(n)},
\end{equation}
in which the second equation is the Poisson probability of exactly one representation \cite[p.~249]{W71a}. Here $s(n)$ is the model's expected number of representations. The letter $s$ alone, as in `exactly $s$', is the number of representations that a rule asks for. Wunderlich predicted about $250$ terms up to $5000$ \cite[pp.~253--254]{W71a} and stated no rate of growth: he wrote that he ``was unable to find a function which satisfies the recursions'' \cite[p.~251]{W71a}. The model is known to fail at the classical initial set $\{1,2\}$. Wunderlich found that the three initial sets he computed ``have densities which deviate from the expected value as well as from each other'' \cite[p.~254]{W71a}. Gibbs and McCranie write: ``If the distribution of Ulam numbers could be treated as random, the expectation would be for the density to decrease asymptotically towards zero'' \cite[p.~1]{GM}.

\emph{A way out of the count.} Let $W=(\frac13,\frac23)$ be the middle third of the circle. No sum of two points of $W$ lies in $W$ (Lemma~\ref{lem:arc}, in the case of the middle third). Suppose that nearly all the terms of a sequence have their phase in $W$ at some frequency. Then an integer whose phase lies in $W$ is never a sum of two such terms: every representation of it uses a term outside $W$. If such terms are few, so are its representations. The classical sequence is arranged in this way. At $\theta=0.409258580317$, all but $104$ of its $666\,285$ terms in $[10^6,10^7)$ have their phase in $W$; within $\pm2\cdot10^{-10}$ of this $\theta$ the number ranges from $95$ to $278$ (Section~\ref{sec:classical}). This is a heuristic, like the count. It shows how the obstruction can be removed. It does not prove linear growth, and it does not say why the sequence comes into this arrangement and stays in it. The summand torus of Section~\ref{sec:torus}, drawn there, is the picture of it. A representation $n=p+q$ is the point $(\{p\theta\},\{q\theta\})$ of $\T^2$, and by the lemma the patch $W\times W$ holds no representation of an integer of $W$ (Figure~\ref{fig:torus5}).

\emph{Two regimes, and an arrangement put in on purpose (computed).} A thick random initial set is a random subset of an interval $[1,L]$ that keeps each integer with a fixed probability $p$ (Section~\ref{sec:regimes}). From such sets the density often decreases: in twenty-three of sixty-four sequences. All twenty-three follow one curve, falling by a factor of about $0.72$ at each doubling (Table~\ref{tab:regimes}). Most of the other forty-one keep a positive density (Table~\ref{tab:regimes}). Wunderlich's recursion~\eqref{eq:wrec}, started from the initial set $\{1,2\}$, follows that curve to within $1.1$ per cent where we stored it.

Now tilt the initial set strongly towards the arc opposite zero of a circle of frequency $\theta_0$ chosen in advance. Each $n$ is kept with probability $p\cdot(1-a\cos2\pi\theta_0n)$, with strength $a=0.6$ or $0.9$. This keeps more of the integers whose phase is near $\frac12$, the centre of the middle third, and fewer of those near zero. All forty-two sequences level off and take $\theta_0$ (Section~\ref{sec:planted}). Tilted towards zero instead, one of forty-two takes $\theta_0$ and levels off. Twenty-three decrease, and eighteen keep a positive density at other frequencies.

The recursion, iterated from twenty-four of the same initial sets, switches too (Section~\ref{sec:recursion}). From all twelve tilted opposite zero it levels off and takes the chosen frequency. From all twelve tilted towards zero it follows the decreasing curve. So the model is not simply wrong: the model, in our runs, also levels off. The rule does so more readily. At weaker tilts the sequence takes the frequency and the recursion from the same set does not: at $L=2000$ and strength $a=0.30$, six of six against none of six.

We read the two observations about $U(1,2)$, its hidden frequency and its linear growth, as one phenomenon. The reading rests on three things of different strength. A positive upper density forces a frequency at which the mean cosine of the terms is negative at infinitely many heights (proved, \cite{HF}). If all but finitely many terms lie on a sum-free arc at some frequency, the lower density is positive (proved, Section~\ref{sec:why}); short of that, the step from a frequency to a positive density is only heuristic. And in the experiments of Section~\ref{sec:planted} a sequence that takes the planted frequency has a levelled density (computed). The exceptions are two sequences of the wider experiment of Table~\ref{tab:dose}, which has six strengths and three lengths. At $L=8000$ they took the frequency and were still on the decreasing curve.

\emph{The first terms (computed).} The initial sets above are thick: hundreds or thousands of integers. The classical sequence starts from two and has $26$ terms below one hundred. From such short starts the picture is different (Section~\ref{sec:first}). In 1971 Wunderlich started his model not from the terms but from smooth profiles of $p(n)$ below one hundred. Two of them, one constant and one linear, were matched to that number, $26$, and from both the model decreased. Started instead from those $26$ terms themselves, it levels off, with its strongest frequency $1.2\cdot10^{-5}$ from that of $U(1,2)$. We then took sixty random sets of $26$ numbers from $1$ to $100$ and sixty of $20$ numbers from $1$ to $69$. The numbers are terms by declaration, and the rule acts past the largest. The model decreases from forty-nine of the first sixty and from fifty-seven of the second. The sequences grown from all $120$ sets grow linearly, as far as computed. Why they do we do not know; the model does not explain it. In these runs, with a start of only twenty to twenty-six numbers, where those numbers stand decides whether the model follows the sequence, not whether the sequence grows linearly.

\emph{What is proved, and what is not known.} We prove the lemma on sum-free arcs (Lemma~\ref{lem:arc}) and its analogue for two frequencies (Section~\ref{sec:diamond}). We prove the case named above, in which positive lower density follows, for every initial set of at least two elements (Section~\ref{sec:why}). For $U(1,2)$ and an irrational frequency that conditional statement is in print (Section~\ref{sec:prior}). We also prove a density bound for initial sets that contain a run $1,\dots,r$ (Section~\ref{sec:runs}). About $U(1,2)$ itself two things are not known: why the terms outside the middle third stay rare, and whether they ever stop appearing; as far as computed they do not. What is not proved is in Section~\ref{sec:proved}; the conclusion, with what else is open, is Section~\ref{sec:conclusion}.

\subsection{Prior work and what is new}\label{sec:prior}
For two-term initial sets many sequences are eventually periodic in their differences (Finch's `regular' \cite{F92a,F92b}) and hence have positive density. This is proved for $(2,v)$ with $v>3$ odd \cite[Theorem~1]{SS} and for $(4,v)$ with $v\equiv1\pmod 4$ \cite[Theorem~5.3]{CF}; the densities of $U(2,v)$ are at least $1/(2(v+1))$ \cite[Corollary~4]{SS}, and those of the second family tend to zero as a power of $v$ \cite[Corollary~5.4]{CF}. Upper bounds are known too: among five consecutive integers above five at most two are Ulam numbers \cite[p.~1]{GM}; $U(1,n)$ has at most $n+1$ terms in any $3n$ consecutive integers past $2n+2$ \cite[Theorem~4.2]{HKSS}, and the density of $U(1,2)$ is at most $6/17$ \cite[Theorem~4.3]{HKSS}. Kravitz's lower bound, quoted in Section~\ref{sec:intro}, uses only that consecutive terms have ratio at most $2$ and that every integer with exactly one representation is a term \cite[\S1]{Kr}, and is stated for the initial set $\{1,2\}$. Kravitz and Steinerberger remark that sequences with ``more than two initial elements have never been actively investigated'' \cite[\S3.4]{KS}.
Funayama measures the effect of a third initial term $x$ on $\{1,2,x\}$ \cite[\S6]{Fun3}. He gives an initial set of $2117$ terms whose sequence has a quadratic irrational frequency, exactly $21$ outliers and a natural density \cite{Fun12}, and an initial set of $20$ terms whose sequence is irregular with differences at most $6$ \cite[Theorem~7]{Fun15}; he shows that if $U(1,2)$ had no natural density, or density zero, it would have infinitely many outliers with respect to every real $\beta$, his letter for the frequency \cite[Remark~6.14]{Fun13}. He also shows that if only finitely many terms of $U(1,2)$ are outliers with respect to an irrational frequency, the gaps are bounded and the lower density is positive \cite[Corollary~4.8]{Fun13}; Section~\ref{sec:why} proves the same conclusion for every initial set of at least two elements, by an elementary argument. For a different rule, $2x+y$, Kuca reports sequences whose density appears to converge to zero \cite[\S7.2]{Ku}.

In the direction from positive density to a frequency, a large Fourier coefficient at a nonzero frequency was known at each single scale, at a frequency that may move with the scale: for $U(1,2)$ of positive upper density it is \cite[Theorem~2.5]{Ch2}, after Ross's theorem for sets with few solutions of $x+y=z$ \cite[Theorem~5.2]{Ross}. Chojecki deduces that ``positive upper density forces a one-dimensional Kronecker component in a Furstenberg limit of the actual Ulam orbit'' \cite{Ch2}, at a frequency of the limit that is not shown to be nonzero in general, and names the passage ``to pass from varying phases to one fixed angle on the raw sequence'' as a step not proved there \cite[\S9, item~2]{Ch2}. What \cite{HF} adds is that step in an averaged form: one fixed nonzero frequency for the sequence itself, at which the mean cosine is negative at infinitely many scales, with the bound above. All of these statements start from positive density.

We know of no statement in print of a sequence of Ulam's rule, from any finite initial set, whose density is shown or reported to decrease to zero, nor of the two regimes below; what we read is listed at the end of the note, under `Code and data'. Reading both 1971 papers of Wunderlich whole, we found three statements that come near: (i) one starting profile from which his model oscillates instead of following the others (Section~\ref{sec:recursion}); (ii) Muller's remark, as Wunderlich reports it, that from the first $20\,000$ terms of $U(1,2)$ ``the density of U appeared to resemble rather closely the density of the primes'' \cite[p.~249]{W71a}; (iii) the periodic regime and its frequency, anticipated --- ``a very strong tendency for the numbers to be periodic'', in the sense that the terms tend to cluster about the multiples of one positive real number \cite[p.~217]{W71b} --- with the question left open ``whether summation sequences in general tend to behave in this way'' \cite[p.~257]{W71a}.

\emph{Plan.} Section~\ref{sec:torus} proposes the summand torus, the representation in which the rest is read. Section~\ref{sec:regimes} gives the decreasing regime, the curve of the 1971 model and a heuristic closure of the model. Section~\ref{sec:planted} gives the effect of a tilt: an initial set tilted towards a sum-free arc of a chosen circle, how strong the tilt must be, and the same switch in Wunderlich's recursion iterated from the same initial sets. Section~\ref{sec:leave} describes the sequences that leave the curve with no tilt put in. Section~\ref{sec:why} proves that, for an initial set of at least two elements, the lower density is positive when from some point on every term has its smaller summand in a fixed finite set, as when only finitely many terms lie outside a sum-free arc, and gives a heuristic for the rest. Section~\ref{sec:small} draws sequences from small initial sets, the classical one included, on the summand torus. Section~\ref{sec:first} starts the 1971 recursion from the first terms of $U(1,2)$ and from random sets of the same size, and compares it with the sequences that the rule grows from those sets. Section~\ref{sec:diamond} places the terms by two frequencies at once. Section~\ref{sec:runs} treats runs of consecutive integers in the initial set: a proved density bound (Proposition~\ref{prop:run}) and its sharpness (Proposition~\ref{prop:equality}), and the rule `between one and $s$ representations'; the bound for a run elsewhere and the proof of the equality case are in the supplement (Section~S1). Section~\ref{sec:proved} lists what is proved and what is computed, and Section~\ref{sec:conclusion} is the conclusion.

\section{The representation: the summand torus}\label{sec:torus}

I propose to read Ulam-type sequences on one object, which I call the summand torus. Its ingredients are standard; what is proposed is to treat the representations themselves as points of one space, and the dictionary below.

\emph{Phases add.} Fix a frequency $\theta$. The phase of a sum is the sum of the phases: $\{(p+q)\theta\}=\{p\theta\}+\{q\theta\}-c$ with $c\in\{0,1\}$. In $U(a,b)$ every term is $ia+jb$ with integers $i,j\ge0$, since every term above $b$ is a sum of earlier terms; so its phase is $i\{a\theta\}+j\{b\theta\}$ modulo $1$, and the two numbers $\{a\theta\}$ and $\{b\theta\}$, fixed by the initial set, determine every phase.

\begin{definition}
The \emph{summand torus} of a $1$-additive sequence $A$ at a frequency $\theta$ is the torus $\T^2=\R^2/\Z^2$, on which a representation $n=p+q$ ($p<q$ in $A$) is the point $(\{p\theta\},\{q\theta\})$. All representations of one integer $n$ lie on the closed curve $x+y\equiv\{n\theta\}\pmod 1$, a diagonal of the torus. A representation has no order, so $(x,y)$ and $(y,x)$ are identified; the quotient of the torus by $(x,y)\mapsto(y,x)$ is a M\"obius band, the \emph{summand strip}, whose edge, the curve $x=y$, is where two equal summands would lie.
\end{definition}

\noindent\begin{minipage}{\textwidth}
\includegraphics[width=\textwidth]{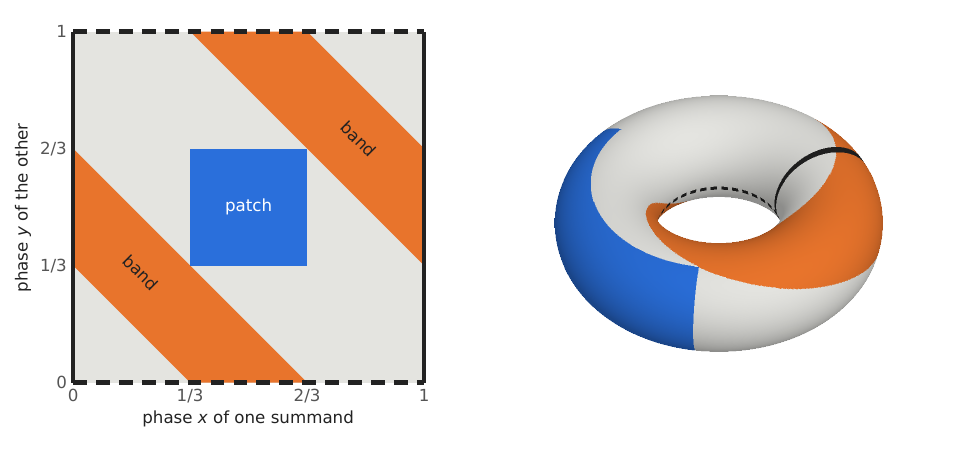}

{\small \emph{The summand torus, two views} (an illustration, with no data). Left: the torus $\T^2$ cut along the two circles $x=0$ and $y=0$ is the unit square of the phases $(x,y)$; its solid edges are glued to each other, and so are its dashed edges. Right: the same torus in space, with the two circles drawn solid and dashed. Blue: the patch $W\times W$, $W=(\frac13,\frac23)$. Orange: the band $\{(x,y):\{x+y\}\in W\}$. They are the two sets of Lemma~\ref{lem:arc}, and they do not meet. Figure~\ref{fig:torus5} draws the square folded along its diagonal $x=y$, because a pair of summands has no order.}
\end{minipage}\medskip

Let $W\subset\T$ be an open arc. Table~\ref{tab:dictionary} lists what the sequence's objects become; the patch, the band and the strips are words of this note, as are the summand torus and strip, the tilt of an initial set and the frequency a sequence takes (Section~\ref{sec:planted}), a sequence that follows the curve or keeps a positive density (Section~\ref{sec:regimes}), and the run cut (the supplement, Section~S1).

\begin{table}[htbp]
\centering
\begin{tabular}{ll}
\toprule
on the sequence & on the summand torus\\
\midrule
the terms whose phase lies in the arc $W$ & the arc $W$ on each axis\\
representations by two such terms & the \emph{patch} $W\times W$\\
integers whose phase lies in $W$ & the \emph{band} $\{(x,y):\{x+y\}\in W\}$ of diagonals\\
representations with exactly one outlier & the \emph{strips} $(W\times W^c)\cup(W^c\times W)$\\
a new term $n$ & a diagonal on which exactly one representation of $n$ lies\\
\bottomrule
\end{tabular}
\caption{The dictionary.}\label{tab:dictionary}
\end{table}

\begin{lemma}\label{lem:arc}
An open arc of $\T$ of width $w$ centred at $c$ contains no sum of two of its points (equal points allowed) if and only if $\|c\|\ge3w/2$, where $\|c\|$ is the distance from $c$ to the nearest integer. Hence $w\le1/3$, with equality only for the arc $(\frac13,\frac23)$. For such an arc the patch does not meet the band.
\end{lemma}
\begin{proof}
The sums of two points of the arc fill the open arc of width $2w$ centred at $2c$ (the whole circle but at most one point if $2w\ge1$). If $3w>1$, this set and the arc have total length more than $1$, so they meet, and $3w/2>\frac12\ge\|c\|$. If $3w\le1$, two open arcs whose widths sum to at most $1$ are disjoint if and only if the distance between their centres, here $\|2c-c\|=\|c\|$, is at least half the sum of their widths, $3w/2$. Since $\|c\|\le\frac12$, this forces $w\le\frac13$, with equality only when $c=\frac12$. A point of the patch has both coordinates in the arc, so its diagonal lies outside the band.
\end{proof}

\emph{The strip of one outlier.} Let $W$ be an open arc of width $w\le\frac12$ and let an outlier have phase $\varphi$. With the outlier's phase as the first coordinate, the representations of integers of the band by this outlier and a term in $W$ lie on the segment of the points $(\varphi,x)$ with $x\in W\cap(W-\varphi)$, of length $\max(0,w-\|\varphi\|)$; for the middle third this is $\frac13-\|\varphi\|$, the outlier's distance beyond the nearer end of the arc. Indeed the term's phase $x$ must lie in $W$ and $\varphi+x$ in $W$. The open arcs $W$ and $W-\varphi$ have width $w$ and centres at distance $\|\varphi\|$; their intersection is one arc (possibly empty) exactly when $w+\|\varphi\|\le1$, which holds as $w\le\frac12$, and its length is then $\max(0,w-\|\varphi\|)$. For $W=(\frac13,\frac23)$ an outlier has $\|\varphi\|\le\frac13$, and its distance from the nearer end, $\frac13$ or $\frac23$, is $\frac13-\|\varphi\|$.

\emph{Where the patch touches the band.} For the middle third the closed patch and the closed band meet in exactly two points, the corners $(\frac13,\frac13)$ and $(\frac23,\frac23)$ of the patch. More precisely, an integer whose phase lies $\varepsilon$ beyond one end of the arc can be the sum of two terms of the arc only if both have their phases within $\varepsilon$ of the other end: if $x,y\in(\frac13,\frac23)$ and $x+y=\frac23+\varepsilon$, then $x,y<\frac13+\varepsilon$, and symmetrically $x+y=\frac43-\varepsilon$ forces $x,y>\frac23-\varepsilon$. Section~\ref{sec:diamond} compares this contact, at two points, with that of the two-frequency set, whose whole boundary lies in the closure of its sum set.

For a finite set $T$ of terms and a frequency $\theta$ put $C=\sum_{m\in T}\cos2\pi\theta m$ and $S=\sum_{m\in T}\sin2\pi\theta m$. The \emph{strength} of $\theta$ on $T$ is $\sqrt{C^2+S^2}/|T|$, and the \emph{centre} of the phases is the point $c\in\T$ with $(\cos2\pi c,\sin2\pi c)=(C,S)/\sqrt{C^2+S^2}$, when $C^2+S^2>0$. The cosine sum alone, the quantity in \cite{St} and in the theorem of \cite{HF}, records whether the terms lean away from zero ($C<0$) or towards it; the centre, and with it the condition of Lemma~\ref{lem:arc}, needs the sine as well.

For arcs the bound $w\le\frac13$ is the two lines of the proof above; the sum-freeness of the middle third is used by Calkin and Erd\H{o}s \cite{CE96}, Gibbs \cite{Gibbs} and Ross \cite{Ross}. Only the full third must be centred opposite zero; a narrower sum-free arc may sit elsewhere (Section~\ref{sec:planted}). By the lemma, if the terms of a sequence have their phases in such an arc, a new term in the arc is never represented by two terms in the arc: its unique representation lies in the strips, or has both summands outside the arc. Figure~\ref{fig:torus3} shows this for $U(5,7)$. The summand torus does not by itself say that an arc exists: that the terms concentrate in one is an observation, not a theorem, wherever this note makes it, and open at $\{1,2\}$; the decreasing sequences of Section~\ref{sec:regimes} show no such arc, and the proved statement in this direction is the theorem of \cite{HF} recalled in Section~\ref{sec:intro}.

\begin{remark}
For a rule that counts representations by three summands the summand torus becomes the three-dimensional torus, and the band a family of planes.
\end{remark}

\emph{What is proposed.} Phases on a circle are Steinerberger's construction \cite{St}; that the phase of a sum is the sum of the phases is the elementary fact behind every Fourier argument on these sequences; the sum-free middle third is used by Calkin and Erd\H{o}s, Gibbs and Ross. What I propose is the representation as one object, with the dictionary of Table~\ref{tab:dictionary}. The split of the representations of an integer in the arc into the three kinds is in print as a count: Funayama counts the pairs with exactly one outlier, with two terms in the band and with two outliers, and shows that the second count is zero for an integer in the band \cite[Definition~2.3 and Lemma~2.4 (F1)]{Fun13}. In the printed works we read for the picture (Steinerberger \cite{St}; Gibbs and McCranie \cite{GM}; Kravitz and Steinerberger \cite{KS}; Ross's thesis and notes \cite{Ross,RossN}; Funayama's \cite{Fun1,Fun13,Fun16}; Chojecki's toral packet \cite{Ch2}) we did not find the square of the two summands' phases: we examined the figures of those we hold as files (about sixty; the images of Ross's online notes we judged by their captions), none of which plots pairs of phases; the nearest is \cite[Fig.~11]{Ross}, which overlays histograms of the larger summand's phase, one curve for each small summand. Nor did we find a two-frequency sum-free set read from a sequence of Ulam's rule; Ross's sum-free set of Section~\ref{sec:diamond} is a construction.

\emph{What the representation is used for in this note.} (i) On the decreasing curve most terms have both summands above $L$ ($0.79$ to $0.94$ of $300$ sampled on $(2^{25},2^{26}]$ in the sequences read), while in the two sequences read at positive density most terms have a summand in the initial set (Section~\ref{sec:regimes}); at the classical sequence no plotted representation lies in the patch (Figure~\ref{fig:torus5}). (ii) It gives the count that motivates the two regimes: a set of density $d$ up to $n$ offers each integer about $d^2n/2$ representations by two of its late elements (those above its initial set), and unless these avoid the set's own elements, as the patch does, the density would have to decrease until $d^2n$ grows no faster than $\ln n$ (in the closure of the model, the supplement, Section~S2, $\lambda\approx\frac12\ln n$); this count is heuristic, and on the decreasing curve the mean number of representations of a non-term is $11.40$ on $(2^{28},2^{29}]$.

\section{The decreasing regime}\label{sec:regimes}

\emph{The computation.} The sequences were computed by a program written from the definition, which keeps for each integer a saturating count of its representations. It reproduces the first $20\,000$ terms of $U(1,2)$ as stored, its list of $U(1,2)$ up to $2^{21}$ passes a recount of every integer's representations by fast Fourier transform with no failure, the initial set $[1,2000]$ gives an eventually periodic sequence of density $2/2001$ (Proposition~\ref{prop:equality}), and on a thick random initial set the same recount finds no failure among $2\,095\,152$ integers up to $2^{21}$, while removing one term produces failures. An initial set is a random subset of $[1,L]$, each integer kept independently with probability $p$, for $p\in\{0.2,0.3,0.4,0.5,0.6,0.75,0.9\}$ and $L\in\{500,2000,8000\}$, three sets for each pair, computed to $2^{29}$ or a time limit; one more set ($L=2000$, $p=0.6$) was computed to $2^{30}$. \emph{The curve} is the median, at each doubling, of the densities by doubling of the ten decreasing sequences with $L=2000$ (the nine of Table~\ref{tab:regimes} and the additional one; on $(2^{29},2^{30}]$ the additional one alone); its values are given below. Wunderlich's recursion~\eqref{eq:wrec} iterated from $p(1)=p(2)=1$ lies within $1.1$ per cent of it where we stored it ($10.14$, $7.30$ and $5.25\cdot10^{-4}$ on the three doublings from $(2^{22},2^{23}]$ to $(2^{24},2^{25}]$). A sequence \emph{follows the curve} when its density by doubling stays close to it, with the tolerance stated with each table as it was computed: in Table~\ref{tab:regimes}, within $5$ per cent of the median of the decreasing sequences with $L=2000$; in Section~\ref{sec:planted}, within $10$ per cent of the curve; in Section~\ref{sec:leave}, within $3$ per cent of the median of the sequences with the same $L$ and $p$. A computed sequence \emph{keeps a positive density} when its density by doubling has levelled off at the largest height computed and it does not follow the curve; the rules of Tables~\ref{tab:regimes}, \ref{tab:planted}, and~\ref{tab:dose}, and Table~S1 of the supplement, are instances of this, each stated with its table. It is a statement at the heights computed, here and below.

\begin{figure}[htbp]
\centering
\includegraphics[width=\textwidth]{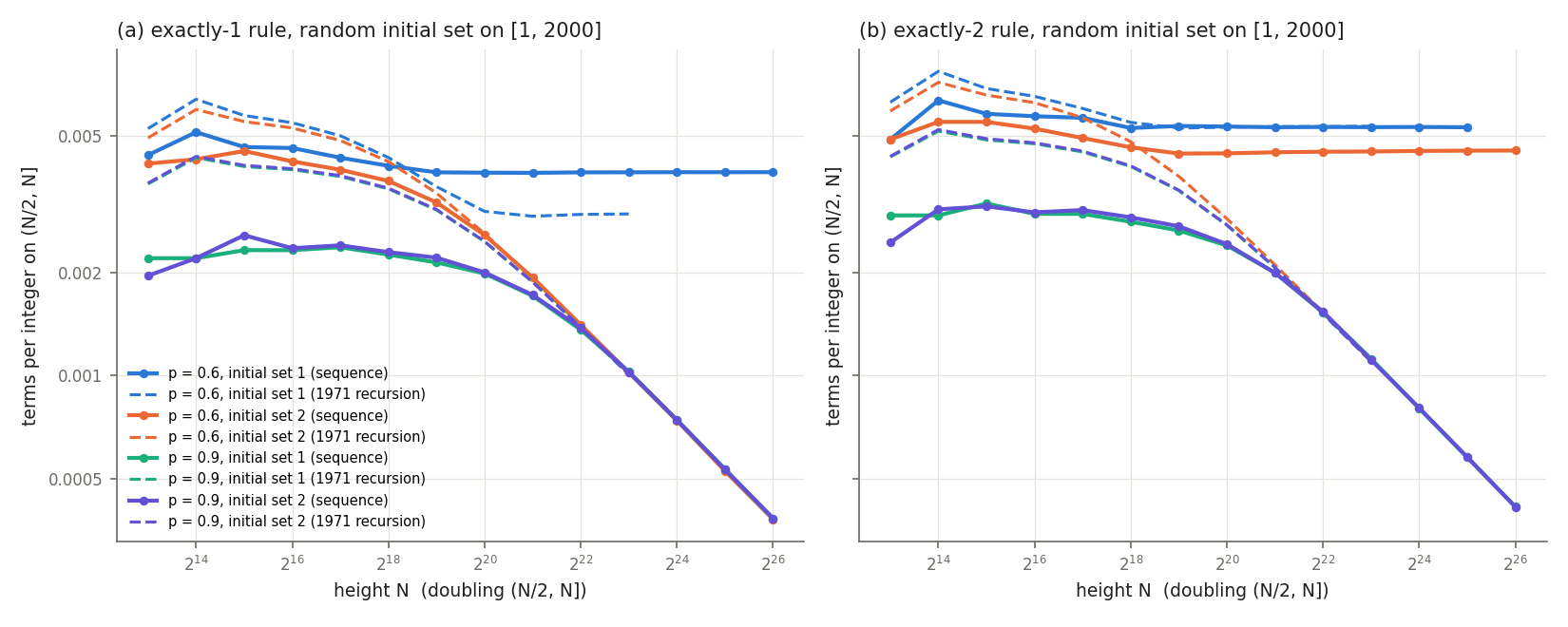}
\caption{Density by doubling from four thick random initial sets on $[1,2000]$, two at $p=0.6$ and two at $p=0.9$, each under two rules: the sequence (solid) and the recursion of Wunderlich's model for the same rule iterated from the same initial set (dashed); (a) the rule `exactly one', (b) the rule `exactly two'. In (a) one sequence levels off (at $3.9\cdot10^{-3}$) and so does its recursion (at $3.0\cdot10^{-3}$); in (b) two sequences level off, one with its recursion (both at $5.3\cdot10^{-3}$) and one whose recursion keeps decreasing; the other curves decrease together.}\label{fig:recursion}
\end{figure}

\emph{The decreasing curve.} From thick random initial sets the density often does not settle: the twenty-three decreasing sequences of Table~\ref{tab:regimes} follow one curve, the same for all of them whatever their density and length (each from the doubling at which it joins the curve), computed up to $2^{29}$ or a time limit (one to $2^{30}$); the curve falls by a factor $0.716$ to $0.724$ a doubling (ratios of its unrounded values), and the twenty-three sequences themselves, from the second doubling after each joins it, by $0.713$ to $0.745$; the other sequences keep a positive density, except two that left the curve and were still slowing at the largest height computed (Table~\ref{tab:regimes}). On $(2^{28},2^{29}]$ the twenty-three densities by doubling lie in $[1.400,1.420]\cdot10^{-4}$; the curve's values are $10.19$, $7.38$, $5.28$, $3.80$, $2.72$, $1.95$, $1.40\cdot10^{-4}$ on the doublings from $(2^{22},2^{23}]$ to $(2^{28},2^{29}]$, and $1.005\cdot10^{-4}$ on $(2^{29},2^{30}]$. The recursion of Wunderlich's model for each sequence's own rule (\eqref{eq:wrec} under `exactly one'; under the other two rules $s(n)e^{-s(n)}$ is replaced by $e^{-s(n)}$ and by $s(n)^2e^{-s(n)}/2$), iterated from the sequence's own initial set, matches the sequence: in the six decreasing sequences compared (three under `exactly one', one under the rule that admits an integer with no representation, two under `exactly two'), the ratio of the sequence to the recursion lies between $0.984$ and $1.019$ on the two or three doublings from $2^{20}$ or $2^{21}$ up to $2^{23}$, where the stored recursions end; on the last doubling four of the six rise (by $0.002$ to $0.035$) and two fall (by $0.001$ and $0.002$). Before that it rises towards one from below ($0.57$ to $0.88$ on the four doublings from $(2^{14},2^{15}]$ to $(2^{17},2^{18}]$); the two other rules are the same rule with `exactly one' replaced by `none' or by `exactly two'. Figure~\ref{fig:recursion} draws eight such comparisons, three of them for sequences that level off.

\emph{A closure of the model.} In a mean-field form the model admits a heuristic closure with no fitted constant; it is given, with its two claims, in the supplement (Section~S2), and Table~\ref{tab:closure} compares it with a computed sequence (within one per cent from $2^{21}$ to $2^{30}$). The closure's count of terms up to $N$ is asymptotically $(2/\sqrt\pi)\sqrt{N\ln N}$, a limiting form approached slowly. A computer-assisted proof of the expansion to the next order of the recursion's own count, for the recursion~\eqref{eq:wrec} from $p(1)=p(2)=1$, is in the supplement; the section on the use of AI tools says how it was made. The note does not depend on it.

\begin{table}[htbp]
\centering
\begin{tabular}{rccccc}
\toprule
doubling $j$ & computed $d_j$ & closure, $\pi/2$ & ratio & closure, effective constant & ratio\\
\midrule
$20$ & $1.926\cdot10^{-3}$ & $1.871\cdot10^{-3}$ & $1.029$ & $1.951\cdot10^{-3}$ & $0.987$\\
$21$ & $1.402\cdot10^{-3}$ & $1.352\cdot10^{-3}$ & $1.037$ & $1.407\cdot10^{-3}$ & $0.997$\\
$22$ & $1.018\cdot10^{-3}$ & $9.757\cdot10^{-4}$ & $1.044$ & $1.014\cdot10^{-3}$ & $1.005$\\
$23$ & $7.346\cdot10^{-4}$ & $7.036\cdot10^{-4}$ & $1.044$ & $7.300\cdot10^{-4}$ & $1.006$\\
$24$ & $5.266\cdot10^{-4}$ & $5.070\cdot10^{-4}$ & $1.039$ & $5.253\cdot10^{-4}$ & $1.002$\\
$25$ & $3.807\cdot10^{-4}$ & $3.651\cdot10^{-4}$ & $1.043$ & $3.778\cdot10^{-4}$ & $1.008$\\
$26$ & $2.722\cdot10^{-4}$ & $2.627\cdot10^{-4}$ & $1.036$ & $2.715\cdot10^{-4}$ & $1.002$\\
$27$ & $1.953\cdot10^{-4}$ & $1.889\cdot10^{-4}$ & $1.034$ & $1.951\cdot10^{-4}$ & $1.001$\\
$28$ & $1.402\cdot10^{-4}$ & $1.358\cdot10^{-4}$ & $1.033$ & $1.401\cdot10^{-4}$ & $1.001$\\
$29$ & $1.005\cdot10^{-4}$ & $9.753\cdot10^{-5}$ & $1.030$ & $1.005\cdot10^{-4}$ & $1.000$\\
\bottomrule
\end{tabular}
\caption{The density by doubling on $(2^j,2^{j+1}]$ of the sequence from one thick random initial set ($L=2000$, $p=0.6$), computed to $2^{30}$, against the heuristic closure of Wunderlich's model, with the constant $\pi/2$ and with the effective constant of the closure's self-consistent profile; no constant is fitted.}\label{tab:closure}
\end{table}

\emph{Which initial sets decrease.} There is no sharp threshold in $p$: at five of the twenty-one pairs $(p,L)$ some sequences keep a positive density and others follow the curve (at two more, $(8000,0.5)$ and $(8000,0.9)$, a sequence that had followed it left it and is still slowing), and the share that follows it rises with $L$; in $p$ it is not monotone (Table~\ref{tab:regimes}). With three sets for each pair these shares are rough. At $L=500$ none of the twenty-one sequences follows the curve: in these computations no sequence at $L=500$ decreases, and at $L=8000$, $p=0.2$ one of three does. The initial set $[1,L]$ itself, $p=1$, gives an eventually periodic sequence for every $L\ge6$ (Proposition~\ref{prop:equality}); $L=2,3,4$ give $U(1,2)$.

\begin{table}[htbp]
\centering
\begin{tabular}{rccccccc}
\toprule
$L$ & $p=0.2$ & $0.3$ & $0.4$ & $0.5$ & $0.6$ & $0.75$ & $0.9$\\
\midrule
$500$ & $0$ & $0$ & $0$ & $0$ & $0$ & $0$ & $0$\\
$2000$ & $0$ & $0$ & $0$ & $2$ & $2$ & $2$ & $3$\\
$8000$ & $1$ & $0$ & $2+1$ & $2+1$ & $3$ & $3$ & $2+1$\\
\bottomrule
\end{tabular}
\caption{Of the three random initial sets at each $(p,L)$, the number whose sequence follows the decreasing curve at the largest height computed; `$+1$' marks a sequence that followed it for at least three doublings and then left it (for positive density in one, still slowing at the largest height in two). All the others keep a positive density: on the last doubling computed their local exponent $1+\log_2(d_{j+1}/d_j)$, with $d_j$ the density by doubling on $(2^j,2^{j+1}]$, is $1.00\pm0.01$. At $L=2000$, $p=0.6$ the additional sequence computed to $2^{30}$ also follows the curve; at $L=500$, $p=0.9$ one sequence left the curve after two doublings.}\label{tab:regimes}
\end{table}

\emph{The two regimes on the summand torus.} The eleven sequences with positive density from thick initial sets that we read at $L=2000$, under the rules `exactly $s$' with $s=1,\dots,4$ (the same program with the rule's count changed; stored with the package), each carry one low frequency of strength $0.85$ to $0.91$ on the terms of $(2^{23},2^{24}]$ (sought in $[2^{-20},\frac12]$), against $0.04$ to $0.05$ for the same number of integers drawn at random from the same doubling; its wavelength is $1.10$ to $1.16\,L$ in nine of them, and $0.21\,L$ and $0.54\,L$ in the two of the rule `exactly four' with $p=0.9$; the strength is $0.78$ to $0.87$ for the small initial sets we read, under the rules `exactly $s$' with $s=2,3,4$, $\{1,\dots,4\}$, $\{1,\dots,6\}$, $\{1,\dots,12\}$ and $\{1,\dots,16\}$, and $0.997$ to $1.000$ for three sequences from thick initial sets: the one from $[1,2000]$, which is eventually periodic (Proposition~\ref{prop:equality}), and two under the rule `none', which repeat with period $4050$ from $2022$ and with period $2561$ from $25\,309$, up to $2^{22}$ (computed). For $U(1,2)$ the mean cosine printed by Steinerberger is $-0.794$ \cite{St}, so its strength over the first $N$ terms, in the limit he reports, is at least $0.794$. In the decreasing sequences there is no frequency above a detection floor of about $0.06$ (set by about $6\,000$ terms a doubling), with one weak trace in one sequence of the rule `exactly two'. Both summands of a term are above $L$ for $0.79$ to $0.94$ of $300$ evenly spaced terms of $(2^{25},2^{26}]$ in five decreasing sequences of the rules `exactly one' and `exactly two' ($0.99$ of $2\,000$ on $(2^{29},2^{30}]$ in the sequence of Table~\ref{tab:closure}), against $0.14$ and $0.22$ in two sequences with positive density ($L=2000$, $p=0.3$ and $0.6$), on $(2^{23},2^{24}]$ and $(2^{25},2^{26}]$. In the one sequence read, the sequence of Table~\ref{tab:closure}, the numbers of representations of about $4\,000$ non-terms drawn at random from $(2^{28},2^{29}]$ have mean $11.40$ and variance $11.05$, while one sequence with positive density ($L=2000$, $p=0.3$) has mean $626$ and variance $7.6\cdot10^5$ on $(2^{23},2^{24}]$. In the sequences read, then, a levelled sequence carries a strong frequency, and in the two read for it most of its terms have a summand in the initial set. A decreasing one has no frequency above the floor (one weak trace apart), and most of its terms have both summands above $L$.

\section{The switch: a tilt of the initial set}\label{sec:planted}

\subsection{A planted frequency}
We say that a sequence \emph{takes} a frequency $\theta_0$ when the strongest frequency of its last doubling lies within $1/L$ of $\theta_0$, where $[1,L]$ is the interval of the initial set, with a strength more than three times the largest of five shuffled controls of the same count; with each count we give the distances measured. We chose a frequency $\theta_0\in\{0.2718,0.3819\}$ and drew thick random initial sets on $[1,2000]$, each $n$ kept with probability $p(1\pm a\cos2\pi\theta_0n)$, $p=0.5$, $a\in\{0.6,0.9\}$, with the same random draws for both signs and for the untilted control $a=0$, three draws each, computed to $2^{22}$ by the program of Section~\ref{sec:regimes} with only its draw of the initial set changed. With the sign for which the initial set is tilted towards the arc opposite zero of the circle of frequency $\theta_0$ (the real part of the initial set's Fourier coefficient at $\theta_0$ negative: the set leans to the open half of the circle opposite zero, whose centre $\frac12$ is the centre of the middle third), all twelve sequences keep a positive density (the density by doubling falls by less than a tenth over the last doubling) and take $\theta_0$: their strongest frequency is within $1.44\cdot10^{-5}$ ($0.03/L$) of $\theta_0$, with strength $0.906$ to $0.973$ against $0.018$ to $0.031$ for shuffled controls. Here and in Table~\ref{tab:dose} the strongest frequency was sought in $[10^{-3},\frac12]$; sought from $2^{-18}$, every count of Table~\ref{tab:planted} and of Table~\ref{tab:dose} at $L=500$ and $2000$ is the same, and these controls read $0.035$ to $0.044$. With the other sign none of the twelve takes $\theta_0$ (the nearest strongest frequency is $77/L$ from it): eight decrease (six at the curve's rate, $0.72$ to $0.73$ a doubling, and two more slowly, $0.83$ and $0.85$) and four keep a positive density. The six that are not on the curve each carry one low frequency unrelated to $\theta_0$, of wavelength $1.10$ to $1.16\,L$ in five and $0.55\,L$ in one (Table~\ref{tab:recursion}); our first reading, whose search began at $10^{-3}$, showed it at a multiple, $0.0013$ to $0.0018$. The untilted control gives two decreasing sequences, one of them more slowly and at the same low frequency, and one with positive density at it, none taking $\theta_0$ (Table~\ref{tab:planted}).

\begin{table}[htbp]
\centering
\begin{tabular}{lcc}
\toprule
initial set & takes $\theta_0$ & positive density\\
\midrule
tilted opposite zero ($a=0.6$, $0.9$; $\theta_0=0.2718$, $0.3819$) & $12$ of $12$ & $12$ of $12$\\
tilted towards zero (same) & $0$ of $12$ & $4$ of $12$\\
untilted ($a=0$) & $0$ of $3$ & $1$ of $3$\\
\bottomrule
\end{tabular}
\caption{Sequences from initial sets tilted towards a frequency $\theta_0$ chosen in advance, to $2^{22}$.}\label{tab:planted}
\end{table}

The same experiment at ten further frequencies ($L=2000$, $p=0.5$, $a=0.6$, the same three draws, both signs, to $2^{22}$) gave the same outcome at each: all thirty sequences from initial sets tilted opposite zero keep a positive density (by the rule of Table~\ref{tab:dose}), and the strongest frequency of each is within $3.4\cdot10^{-5}$ ($0.07/L$) of $\theta_0$; of the thirty tilted towards zero one takes $\theta_0$: it levels off, and its strongest frequency, of strength $0.755$, lies $3.7\cdot10^{-4}$ ($0.74/L$) below $\theta_0$; fourteen follow the decreasing curve (one of them with its strongest frequency $0.83/L$ from $\theta_0$, of strength $0.18$, below three times its controls), one decreases off it, and fourteen keep a positive density at other frequencies (the strongest frequency in $[10^{-3},\frac12]$ of each is at least $97/L$ from $\theta_0$). The ten frequencies, the strengths and the controls are in the supplement (Section~S3). This is one size, one strength and one height.

In these forty-two sequences (one length, $p=0.5$, to $2^{22}$) a tilt with $a=0.6$ or $0.9$ towards the arc opposite zero was followed by a positive density at that circle's frequency; the same tilt with the opposite sign was not, except once, at a frequency $0.74/L$ from that circle's; at that frequency the initial set's Fourier coefficient, divided by its size, is $-0.095-0.043i$, so there the set is tilted towards the arc opposite zero (computed). This is the sign of the tilt's own profile there: for the weights $1+a\cos 2\pi\theta_0 n$ on $[1,L]$, at each $\theta_0$ and $a$ of this section, the coefficient has negative real part at every offset from $0.55/L$ to $0.95/L$ from $\theta_0$ and positive real part within $0.45/L$ of it (computed on a grid of step $0.01/L$). This is computed, not proved, and says nothing about why. Initial sets built for a prescribed frequency are known: Funayama gives an explicit initial segment of $2116$ integers in $[1,31626]$ whose continuation by Ulam's rule has the quadratic irrational frequency $(1261-\sqrt{3601})/14040$ and exactly $21$ terms outside the middle third, with a computer-assisted proof \cite{Fun12}; with its next term, $31650$, it is the initial set of $2117$ terms of Section~\ref{sec:prior}. Ross proposed an earlier construction of an irregular $1$-additive set of positive density with an irrational rotation \cite[Proposition~7.3]{Ross}. The experiment here is of a different kind: the initial set is random and only tilted towards $\theta_0$, and what it shows, measured and not proved, is that the direction of the tilt decides, but for the one exception above, whether the sequence takes up $\theta_0$.

\subsection{The strength needed}\label{sec:dose}
We repeated the experiment with the tilt opposite zero only, $p=0.5$, at six strengths $a$ and three lengths $L$ (Table~\ref{tab:dose}); the real part of the initial set's Fourier coefficient at $\theta_0$, divided by its size, is about $-a/2$ on average over the six sets of a cell ($-0.660a$ to $-0.475a$). Below a certain strength of the tilt nothing is taken: with $a\le0.10$ no sequence takes the chosen frequency, at any of the three lengths, and at $L=500$ untilted initial sets keep a positive density anyway. Taking $\theta_0$ and keeping a positive density are two different things here: at $L=500$ every sequence keeps a positive density, the untilted ones too, below $a=0.30$ mostly at some other frequency, while at $L=8000$ the untilted sequences and those with $a\le0.10$ all follow the curve. At $L=500$ and $L=2000$ every sequence that takes $\theta_0$ has levelled off. We read no trend in $L$ from this table: its rows are at different heights and a cell has six sequences from three draws. (At $L=2000$ five of the six sequences at $a=0.05$ and at $0.10$ keep a positive density at other frequencies, against one of three untilted; with three draws we read nothing into it.) A dependence on $L$ is seen in the recursion (Section~\ref{sec:recursion}). The median distance of the taken frequency from $\theta_0$ is $1.4\cdot10^{-4}$, $1.3\cdot10^{-5}$ and $2.7\cdot10^{-6}$ at $L=500$, $2000$ and $8000$. The recount of every integer's representations that checks the program reached only $2^{24}$ at $L=8000$, and two sequences at $L=8000$ counted as taking $\theta_0$ were still on the decreasing curve at $2^{25}$ (strength $0.51$ and $0.58$).

\begin{table}[htbp]
\centering
\begin{tabular}{rccccccc}
\toprule
$L$ & $a=0$ & $0.05$ & $0.10$ & $0.15$ & $0.20$ & $0.30$ & $0.45$\\
\midrule
$500$ & $0$ ($3$ of $3$) & $0$ ($6$) & $0$ ($6$) & $1$ ($6$) & $1$ ($6$) & $5$ ($6$) & $6$ ($6$)\\
$2000$ & $0$ ($1$ of $3$) & $0$ ($5$) & $0$ ($5$) & $1$ ($3$) & $2$ ($3$) & $6$ ($6$) & $6$ ($6$)\\
$8000$ & $0$ ($0$ of $3$) & $0$ ($0$) & $0$ ($0$) & $1$ ($0$) & $6$ ($5$) & $6$ ($6$) & $6$ ($6$)\\
\bottomrule
\end{tabular}
\caption{Initial sets on $[1,L]$, each $n$ kept with probability $\frac12(1-a\cos2\pi\theta_0n)$, $\theta_0\in\{0.2718,0.3819\}$, three draws for each, so six sequences a cell for $a>0$ and three untilted ones ($a=0$, $\theta_0=0.2718$, the same draws); computed to $2^{22}$ for $L=500$, $2000$ and to $2^{25}$ for $L=8000$. First figure: the number of the six whose strongest frequency in the last doubling lies within $1/L$ of $\theta_0$ (measured: at most $0.30/L$ at $L=500$, $0.07/L$ at $L=2000$, $0.08/L$ at $L=8000$) with strength more than three times the largest of five shuffled controls. In brackets: the number that keep a positive density (the density by doubling falls by less than a tenth over the last doubling and is not within $10$ per cent of the curve).}\label{tab:dose}
\end{table}

\subsection{The same switch in the 1971 recursion}\label{sec:recursion}
\emph{(a) The tilted initial sets.} We iterated the recursion~\eqref{eq:wrec} from the actual $24$ tilted initial sets of Table~\ref{tab:planted} and its $3$ untilted ones, by the recursion's program of Section~\ref{sec:regimes} (the one compared there with the sequences) with only its initial profile read from the set ($p(n)=1$ on the set, $0$ elsewhere in $[1,L]$), to $2^{23}$, and read it on $(2^{21},2^{22}]$ with the reader of Table~\ref{tab:planted}, each integer weighted by $p(n)$ (Table~\ref{tab:recursion}). In this subsection a run, of the sequence or of the recursion, follows the curve when its density by doubling is within $10$ per cent of the curve on the two doublings up to $2^{22}$, and levels off when it falls by less than a tenth over the last doubling; it takes $\theta_0$ as in Section~\ref{sec:planted}, with its strongest frequency sought in $[2^{-18},\frac12]$ (for the twelve of Table~\ref{tab:planted}, within $0.03/L$ of $\theta_0$, and for their recursions within $0.06/L$). A run that neither follows the curve nor levels off is said to leave the curve; it is at a low frequency when its strongest frequency is below $10^{-3}$ and stronger than three times the largest control; a control is the same number of integers drawn uniformly on the doubling read, for a sequence, or the values $p(n)$ permuted within that doubling, for the recursion.

\begin{table}[htbp]
\centering
\small
\begin{tabular}{>{\raggedright\arraybackslash}p{0.22\textwidth}>{\raggedright\arraybackslash}p{0.34\textwidth}>{\raggedright\arraybackslash}p{0.34\textwidth}}
\toprule
initial sets & sequence & recursion from the same set\\
\midrule
tilted opposite zero ($12$) & levels off and takes $\theta_0$: $12$ (strength $0.900$ to $0.952$ on this reader's grid, which reads up to $2.3$ per cent low; $0.906$ to $0.973$ in Section~\ref{sec:planted}) & levels off and takes $\theta_0$: $12$ (strength $0.88$ to $0.96$; level $0.94$ to $1.03$ of the sequence's)\\
tilted towards zero ($12$) & on the curve: $6$; the other $6$ at a low frequency (wavelength $1.10$ to $1.16\,L$ in five, $0.55\,L$ in one; strength $0.73$ to $0.89$) & on the curve: $12$ (density $1.398$ to $1.400\cdot10^{-3}$ against $1.4075\cdot10^{-3}$ for the recursion from $p(1)=p(2)=1$; no frequency: strength $0.038$, the value of its shuffled control)\\
untilted ($3$) & on the curve: $1$; at the low frequency: $2$ (wavelength $1.13$ and $1.14\,L$) & on the curve: $3$\\
\bottomrule
\end{tabular}
\caption{The sequences of Table~\ref{tab:planted} and Wunderlich's recursion iterated from the same initial sets, read on $(2^{21},2^{22}]$.}\label{tab:recursion}
\end{table}

\emph{(b) A smooth tilted profile.} From the profile $p(n)=\frac12(1\mp a\cos2\pi\theta_0n)$ on $[1,L]$, with no random draw and $\theta_0=0.2718$ or $0.3819$, the recursion with the sign opposite zero levels off and carries one frequency at $\theta_0$ (strength $0.87$ to $0.91$ at $2^{24}$) from $a$ between $0.45$ and $0.50$ at $L=500$, between $0.35$ and $0.40$ at $L=2000$ and between $0.25$ and $0.30$ at $L=8000$ (steps of $0.05$; read at $2^{24}$ for $\theta_0=0.2718$, where below the bracket it follows the decreasing curve; at $2^{22}$ the same brackets for both $\theta_0$, except at $L=2000$, $\theta_0=0.3819$, where it is $0.30$ to $0.45$ with $0.35$ and $0.40$ not run, and at $L=8000$, $\theta_0=0.2718$, where the run at $a=0.30$ has taken $\theta_0$ but not yet levelled off). With the other sign its density on the last doubling is within $3.4\cdot10^{-5}$ (relative) of the untilted run up to $a=1$. These are three lengths; we state no law.

\emph{(c) Weak tilts.} Like for like at weak tilts, we iterated the recursion from the actual sets of Table~\ref{tab:dose} (tilt opposite zero). At $L=2000$ and $a=0.15$, $0.20$, $0.30$ the recursion follows the decreasing curve in all eighteen sets, while the sequence levels off in $3$, $3$ and $6$ of six and takes $\theta_0$ in $1$, $2$ and $6$; at $a=0.45$ both level off and take $\theta_0$ in six of six. At $L=8000$ (ten sets read) the sequence takes $\theta_0$ in six of six at $a=0.20$ while the recursion follows the curve in six of six, and at $a=0.30$ both take $\theta_0$ (four of four). At $L=500$ every sequence levels off (twenty-four of twenty-four, thirteen at $\theta_0$: three within $0.018/L$ and ten at $0.02/L$ to $0.30/L$) and the recursion does in thirteen, ten of them at a low frequency ($\theta$ from $0.001602$ to $0.001657$) and three at $\theta_0$; at that length the sequences level off whatever the tilt. So the recursion from the actual set switches between $a=0.30$ and $0.45$ at $L=2000$ and between $0.20$ and $0.30$ at $L=8000$, in agreement with the smooth profile, and the sequence switches at a smaller strength. Here `takes' is the rule of Table~\ref{tab:dose}, read with the reader of (a).

\emph{(d) Thick random initial sets.} Of the six thick random initial sets of Table~\ref{tab:regimes} whose recursion is stored (rule `exactly one'), two recursions level off and so do their sequences (levels $2.96\cdot10^{-3}$ against $3.91\cdot10^{-3}$, and $8.91\cdot10^{-3}$ against $9.76\cdot10^{-3}$, on $(2^{22},2^{23}]$); each of the two recursions carries a low frequency near its sequence's ($\theta=4.25\cdot10^{-4}$ and $4.27\cdot10^{-4}$ against $4.36\cdot10^{-4}$ and $4.41\cdot10^{-4}$); the other four decrease together at that height (three of them are among the six comparisons of Section~\ref{sec:regimes}).

\emph{(e) The count.} In every case computed in which the recursion and the sequence were run from the same initial set and the recursion levelled off, the sequence did: twelve in (a), six and four in (c), thirteen at $L=500$, two in (d). The converse fails in (a), in (c) and at $L=500$: in (a) eight of fifteen sequences level off (five: four change by less than one per cent over the last doubling and one falls by nine) or leave the curve (three) where the recursion does not; in (c), at $L=2000$, twelve of eighteen at $a\le0.30$; at $L=500$, eleven of twenty-four. Section~\ref{sec:first} iterates the recursion from the first terms of $U(1,2)$.

\emph{(f) In print.} Wunderlich's own table has one starting profile from which his model does not follow the others: from $p(n)=1/n$ for $n<100$ it ``produces an oscillating function which appears to be unstable'', with $S(5000)=417.737$, the model's expected number of terms up to $5000$, against $249.2$ to $249.7$ for his five other starting profiles \cite[pp.~251--253, Fig.~3, Table~I]{W71a}.

\subsection{Why the sign}
The following is heuristic: in the 1971 model linearised about its decreasing solution the deviation obeys $\mathbb E\,\delta(n)=-\kappa\sum_{b\in B}\delta(n-b)$ with $\kappa>0$ (linearise $p=se^{-s}$ about a solution with $s>1$, so that $\delta p=-(s-1)e^{-s}\,\delta s$, and keep in $\delta s$ only the pairs with one summand in $B$; $\kappa=(s(n)-1)e^{-s(n)}$ then varies with $n$, and is taken constant here), so a mode $e^{2\pi i\theta n}$ of constant size exists exactly when $\sum_{b\in B}e^{-2\pi i\theta b}=-1/\kappa$: a mode that neither grows nor decays exists exactly at a frequency where the initial set's Fourier coefficient is negative real and of absolute value $1/\kappa$; we read this as the threshold of growth, which the equation itself does not decide. Away from this onset the sign is no criterion: a mode $r^ne^{2\pi i\theta n}$ with $r>1$ meets the sum with its terms weighted by $r^{-b}$, and a set whose coefficient at $\theta=\frac12$ is positive can have a growing mode there. Consistently with a threshold, the recursion itself switches only above a finite strength of the tilt (Section~\ref{sec:recursion}); the first experiment was run with the other sign and failed, and the sign was then taken from this heuristic. One part of the picture is not heuristic: by Lemma~\ref{lem:arc} an arc centred at zero contains sums of its own points whatever its width, while an arc centred opposite zero is sum-free up to width one third.

\section{Leaving the curve unaided}\label{sec:leave}

We followed $30$ thick random initial sets, with $(L,p)=(2000,0.6)$, $(2000,0.9)$, $(8000,0.4)$, $(8000,0.5)$ and $(8000,0.9)$, towards $2^{30}$ with no tilt put in (computed; twenty-four reached it, six stopped earlier, above $2^{25}$). The five pairs were chosen from Table~\ref{tab:regimes}: at $L=8000$ where it shows escapes ($p=0.4$, $0.5$, $0.9$), and at $L=2000$ where it shows none. At each pair the initial sets of Table~\ref{tab:regimes} whose sequences had followed the curve were continued (fourteen; the one set at $(2000,0.6)$ whose sequence had kept a positive density from the start was not), and sixteen new sets were drawn and all kept. Each is compared with the curve as its own $(L,p)$ follows it: the median of the sequences of the same $(L,p)$ that lie within $3$ per cent of the curve on the doublings from $2^{26}$ to $2^{30}$; in this section a sequence is on the curve while its density by doubling is within $3$ per cent of this median, and it \emph{departs} at the first doubling from which its density by doubling stays more than $3$ per cent above the median, ending more than $10$ per cent above it. Two of the thirty never joined the decreasing curve (above it from $2^{19}$, the first doubling read, they keep a positive density from $2^{20}$ or earlier); of the other $28$, eight left it (two of these were never within $3$ per cent of the curve itself before their departure). The departures by doubling, of the sequences still on the curve entering it, are $1$ of $28$ at $2^{20}$, none of $27$ at $2^{21}$ and at $2^{22}$, $1$ of $27$ at $2^{23}$, $3$ of $26$ at $2^{24}$, none of $23$ at $2^{25}$ and at $2^{26}$, $3$ of $23$ at $2^{27}$, and none of $20$ at $2^{28}$ and at $2^{29}$; with a threshold of $5$ per cent in place of $3$ each moves by at most one doubling and the total, eight, is unchanged. Twenty of the $26$ sequences on the curve at $2^{24}$ were still on it at $2^{30}$.

In these thirty sequences, every departure, and each of the two that never joined the curve, carries one low frequency $\theta^*$ with $1/\theta^*$ between $1.05\,L$ and $1.14\,L$, fixed across doublings (in the two that never joined, read at one doubling). On the doublings from $2^{17}$ to $2^{21}$ such a frequency shows in the early terms with strength $0.05$ to $0.36$ in sequences that stay on the curve (the frequency of each departing sequence, read in a sequence with the same $L$ and $p$ that stays; four sequences in all; the strength is read in a window of $\pm2/W$ around $\theta^*$, $W$ being the length of the doubling, whose lowest edge over these doublings is $9.44\cdot10^{-5}$, so that zero is never inside) and $0.11$ to $0.51$ in those that later leave, more than two doublings before they do. In those four its strength falls to $0.03$ or less between $2^{23}$ and $2^{26}$, while in each sequence that leaves, it stops falling at $0.11$ to $0.20$, two to five doublings before the density departs (in five of the eight at $0.11$ to $0.12$, three to five doublings before), and grows (about $0.2$ two doublings before the departure and $0.22$ to $0.43$ one before); the density lifts off when the strength reaches $0.39$ to $0.76$. At a departure the density does not jump: its decrease slows and stops over about two doublings, and it stays near the curve's level there: on the last doubling computed it is $0.81$ to $1.20$ times the curve's value at the doubling of the departure (its local exponent is $0.94$ to $1.03$ on the last doubling; on the one before it is $0.70$ to $1.02$, three of the eight still slowing), while the frequency's strength grows to $0.86$ to $0.91$. A growing number of the new terms then have a summand below $2L$, while the number of distinct elements of the initial set so used changes little: from the departure to the last doubling by a factor $0.64$ to $1.69$, against $2.5$ to $46$ for the terms with a summand below $2L$. On its last complete doubling the sequence carries one frequency, not a period $P\le4096$: for each such $P$ the share of the terms $m$ of its last complete doubling with $m+P$ a term is at most $1.03$ per cent in the sequence where it is largest and below $0.7$ per cent in the other seven; a period $P$ would give nearly all of them. None of the $20$ sequences still on the curve carries the frequency at $2^{29}$. No initial set of two or more elements is shown to decrease for ever.

\section{Positive density sustaining itself: a proved case and a heuristic}\label{sec:why}

In one case positive density is forced by a short argument. Let $A=U(B)$, where $B$ has at least two elements, so that $U(B)$ is infinite, and suppose that there are a finite set $E$ of positive integers and an $n_0\ge\max B$ such that every term $n>n_0$ has its smaller summand in $E$; let $K=\max E$. If $n>n_0$ is a term, $n=x+y$ with $x<y$, then $x\in E$ and $y=n-x\ge n-K$ is a term. Hence consecutive terms above $n_0$ differ by at most $K$, and the lower density of $A$ is at least $1/K$. The hypothesis holds when, at some frequency, only finitely many terms have their phase outside an open arc $W$ that contains no sum of two of its points: with $M$ the largest of them, a term $n>\max(\max B,2M)$ has its phase in $W$, its two summands cannot both have theirs in $W$, and as $y>n/2>M$ the smaller summand is one of the finitely many. At the frequency $1/2$, with $W$ an arc of width less than $1/3$ about $1/2$, the hypothesis says that only finitely many terms are even; for two starting numbers the sequence is then regular, that is, its differences are eventually periodic, by Finch's theorem \cite[Theorem~1]{F92a}, a stronger conclusion. For $U(1,2)$ this is in print: Funayama shows that if only finitely many terms are outliers with respect to a real $\beta$, his letter for the frequency, then for irrational $\beta$ the gaps are bounded and the lower density is positive \cite[Corollary~4.8]{Fun13}, and for every real $\beta$ the natural density exists and is positive \cite[Remark~6.14]{Fun13}. The argument above is elementary, holds for every initial set of two or more elements and every such arc, and gives the explicit bound $1/K$. The gap bound is attained in Proposition~\ref{prop:equality}, where the smaller summands are $1$ and $L$ and the largest gap is $L$. For $U(2,v)$ with $v>3$ odd, where the smaller summands are $2$ and $2v+2$ (the only even terms \cite[Theorem~1]{SS}), the bound $1/K$ is the $1/(2(v+1))$ of \cite[Corollary~4]{SS}. It does not reach $U(1,2)$ as computed: there the terms outside the middle third keep appearing ($12$, $32$, $56$ and $104$ new ones in the four decades of Section~\ref{sec:classical}), and what would have to be controlled is how often they serve as smaller summands. Nor do we know that any computed sequence of Section~\ref{sec:planted} has only finitely many terms outside its arc. The rest of this section is heuristic.

Inside a sum-free arc a thin sequence cannot stay thin. If $k$ outliers $o_1,\dots,o_k$ occur as smaller summands, each term $m$ in the arc proposes the $k$ candidates $m+o_1,\dots,m+o_k$, and a candidate whose phase lies in the arc becomes a term when exactly one term proposes it. While the terms are sparse, two proposals rarely coincide. Two proposals $m+o_i$ and $m'+o_j$ coincide exactly when the difference of two terms equals the difference of two outliers; when the smaller summands are few and far apart such differences are rare, and when they contain a run of consecutive integers every small difference occurs many times, as in the proof of Proposition~\ref{prop:run}. A proposal $m+o_i$ lands in the arc only when the phase of $m$ lies on the segment of the outlier $o_i$ (Section~\ref{sec:torus}), so, if the phases of the terms were uniformly distributed on the arc, while the terms are sparse their number would multiply by about $\sum_i\max(0,w-\|\varphi_i\|)/w$ over a stretch of length $\max o_i$, where $\varphi_i$ is the phase of $o_i$ and $w$ the width of the arc, and the growth stops only when coincidences become common, that is, at a density of order one. So zero density is unstable as soon as this sum exceeds one, and coincidences are the only brake: this is the heuristic reason why positive density, once present, would sustain itself, and why, without an arc, where two late terms can also represent a candidate, the brake acts at every scale and the density decreases. What this does not explain is where the arc comes from, nor why it persists at $\{1,2\}$. We have not evaluated this sum for any sequence of this note.

\section{Sequences from small initial sets, on the torus}\label{sec:small}

\begin{figure}[htbp]
\centering
\includegraphics[width=0.75\textwidth]{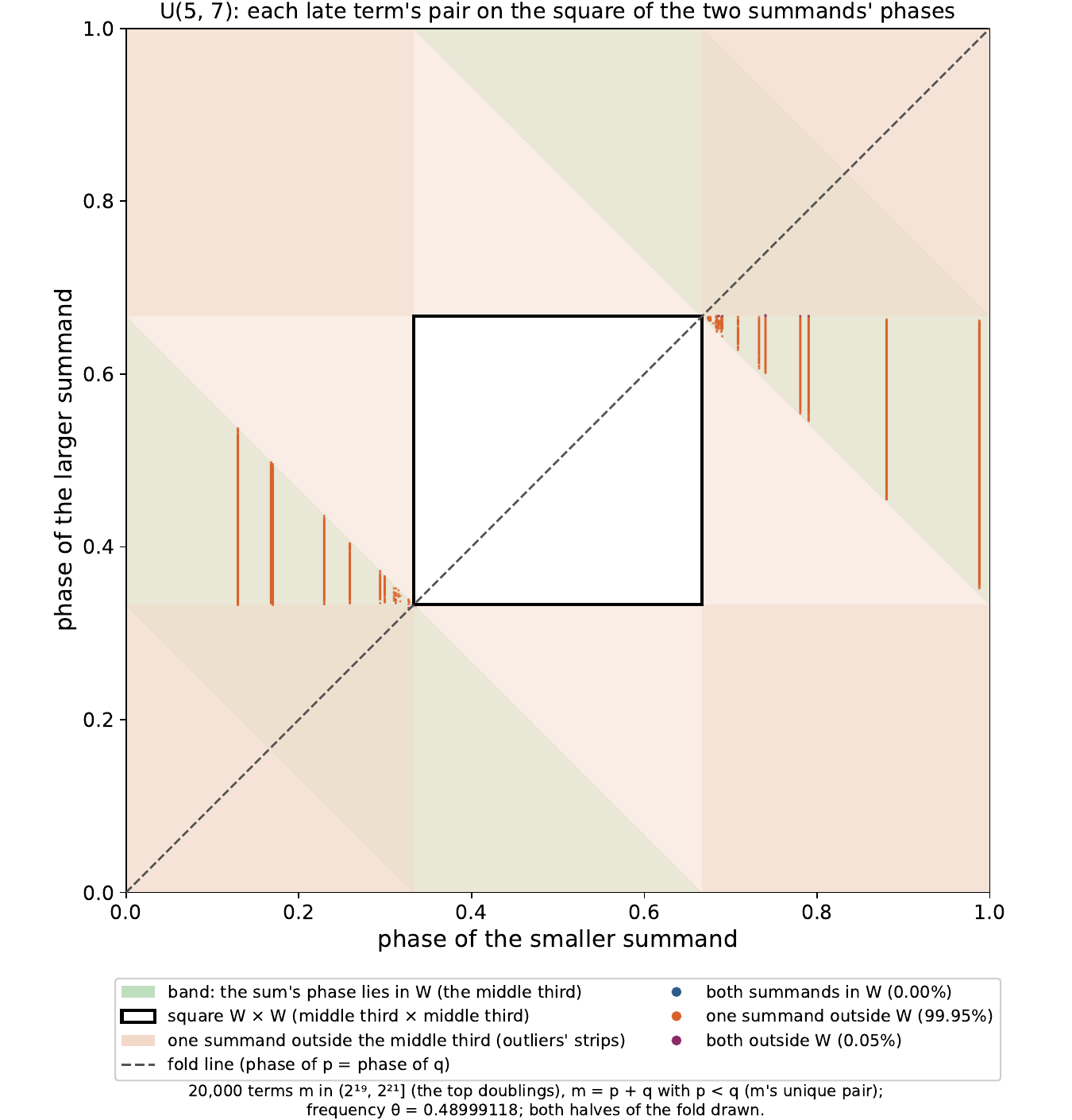}
\caption{$U(5,7)$ on the summand torus at its strongest frequency $\theta=0.4899911788$ (strength $|\sum e^{2\pi i\theta m}|/\text{count}=0.876$ over its $227\,745$ terms above $1000$, of which $99.948$ per cent have their phase in the middle third): the representation $m=p+q$, $p<q$, of each of $20\,000$ terms $m\in(2^{19},2^{21}]$, at (phase of $p$, phase of $q$); both halves of the fold drawn. None lies in the patch; $19\,990$ lie in the strips and $10$ have both summands outside the arc. By the clause after Lemma~\ref{lem:arc}, the representations through an outlier of phase $\varphi$ lie on a segment of length $\frac13-\|\varphi\|$, the outlier's distance beyond the nearer end of the arc, so these segments shorten towards the corners of the patch.}\label{fig:torus3}
\end{figure}

\begin{figure}[htbp]
\centering
\includegraphics[width=\textwidth]{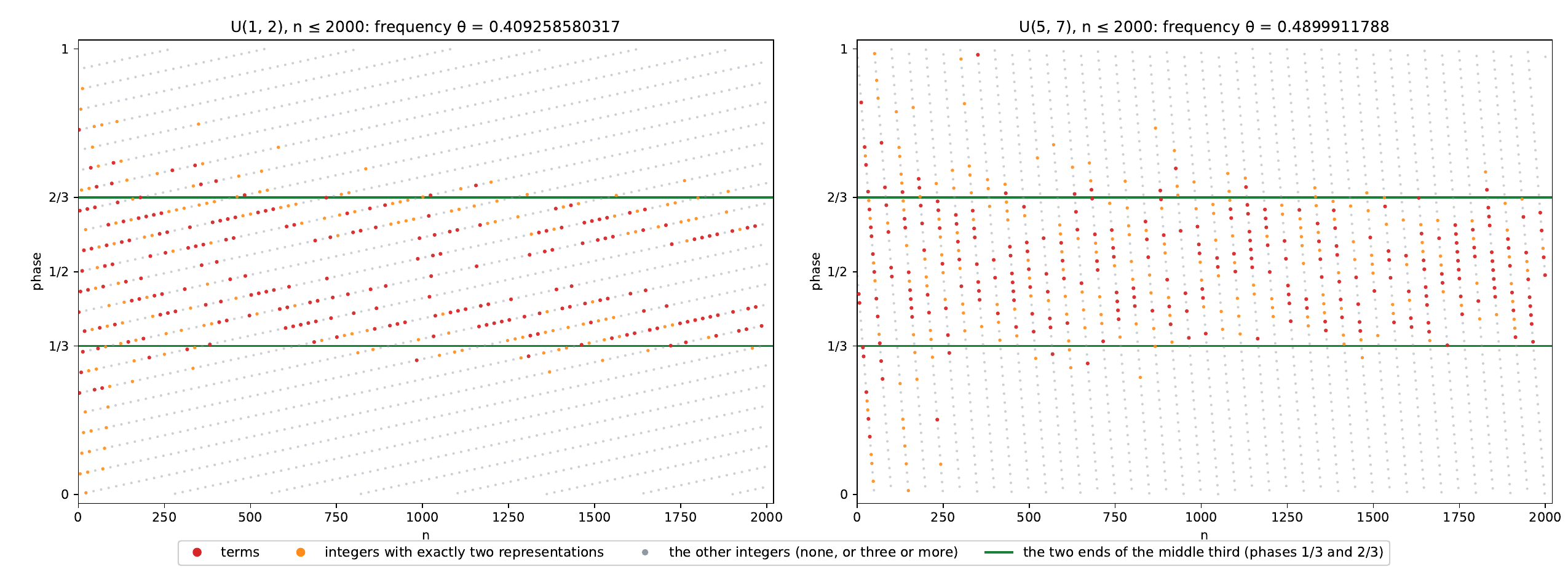}
\caption{The integers $n\le2000$ for $U(1,2)$ (left, $\theta=0.409258580317$) and $U(5,7)$ (right, $\theta=0.4899911788$), each at the height of its phase: terms, integers with exactly two representations, and the other integers; the two horizontal lines are the ends of the middle third. Left: $22\theta=9.0037$, so the integers of one residue modulo $22$ lie along the gently rising rows ($n$, $n+22$, $n+44$, \dots{} raise the phase by $0.0037$); of the $216$ terms, $194$ lie between the two lines, where they are $194$ of the $666$ integers, and $22$ lie outside. Right: $|\theta-\frac12|=0.0100$, so the integers of one parity lie along the steep rows ($n$, $n+2$, $n+4$, \dots{} lower the phase by $0.02$); of the $244$ terms, $216$ lie between the two lines, where they are $216$ of the $668$ integers, and $28$ lie outside.}\label{fig:tube}
\end{figure}

Figure~\ref{fig:torus3} draws $U(5,7)$ on the summand torus, and Figure~\ref{fig:tube} the integers up to $2000$, for $U(1,2)$ and for $U(5,7)$, each at the height of its phase. In both panels the terms crowd between the two horizontal lines: for $U(1,2)$ they are $194$ of the $666$ integers there against $22$ of the $1334$ outside, and for $U(5,7)$ $216$ of $668$ against $28$ of $1332$.

\subsection{The classical sequence on the summand strip}\label{sec:classical}
\begin{figure}[htbp]
\centering
\includegraphics[width=\textwidth]{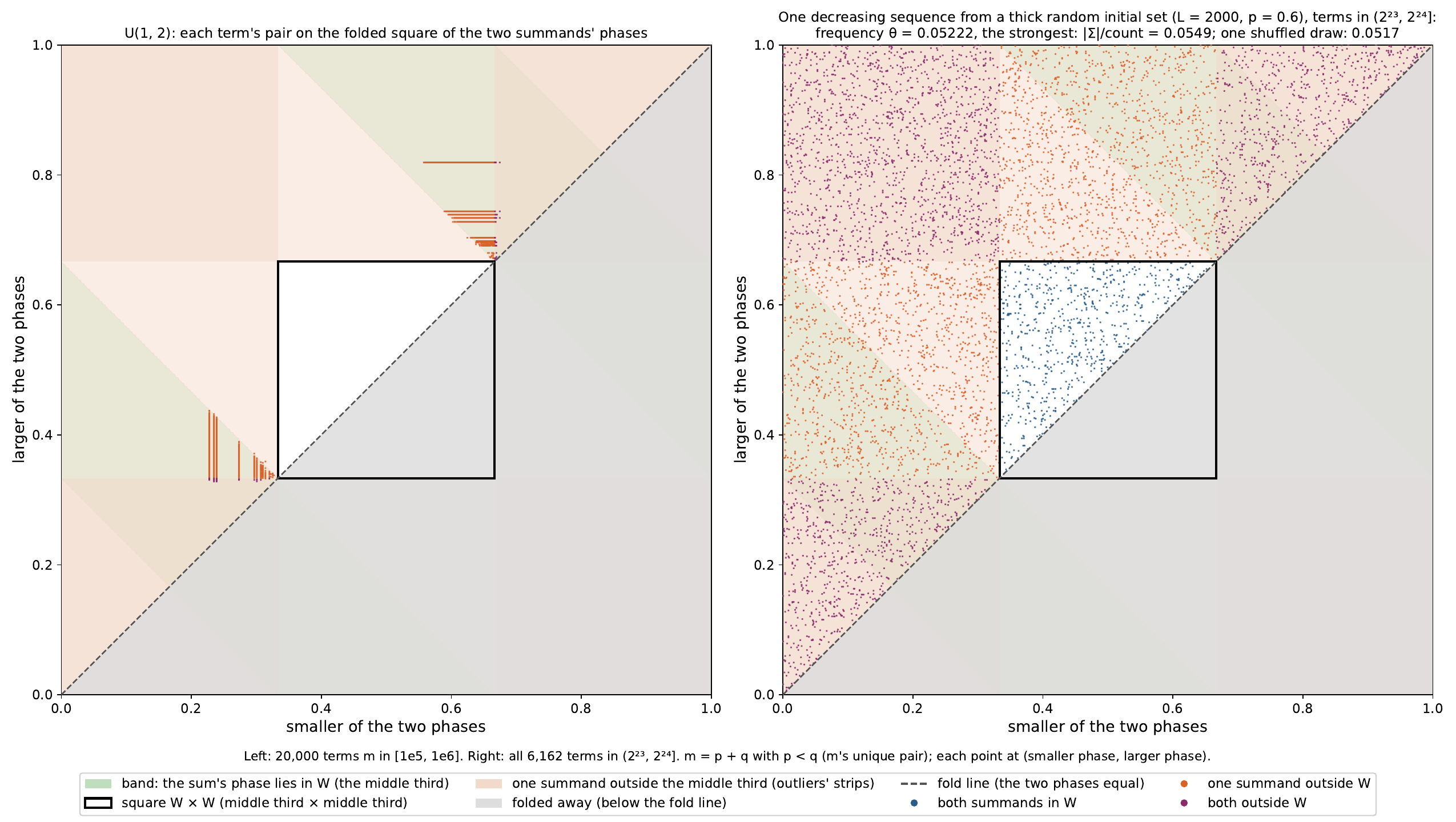}
\caption{Left: $U(1,2)$ at its fitted frequency; the representation $m=p+q$, $p<q$, of each of $20\,000$ terms $m\in[10^5,10^6]$, at (smaller phase, larger phase) on the summand strip; none of the $20\,000$ drawn lies in the patch, and the sum's phase lies in the middle third for $99.9$ per cent. Right: one decreasing sequence (initial set: thick random on $[1,2000]$, $p=0.6$), all $6\,162$ terms in $(2^{23},2^{24}]$, drawn at the frequency $\theta=0.05222$ that maximises the strength among $\theta\ge10^{-3}$ (this reader's floor; towards zero the maximum is the trivial $\theta\to0$); its strength $0.0549$ is within the range of twenty shuffled draws of the same count in the same doubling ($0.0527\pm0.0022$; the data rank fifth of twenty-one), so no frequency stands out, and the representations fill the strip with no patch or band; the sum's phase lies in the middle third for $30.5$ per cent.}\label{fig:torus5}
\end{figure}

Figure~\ref{fig:torus5} draws $U(1,2)$ on the summand strip beside one decreasing sequence. For $U(1,2)$, at its frequency fitted from the terms, $\theta=0.409258580317$, the integers of the arc $(\frac13,\frac23)$ split by their number of representations into none, one and several in shares that move little with height (`none' from $0.5402$ to $0.5585$, `one' from $0.2302$ to $0.2221$ over the four decades): $0.5402$, $0.2302$, $0.2296$ on $[10^3,10^4)$, $0.5512$, $0.2241$, $0.2246$ on $[10^4,10^5)$, $0.5586$, $0.2215$, $0.2199$ on $[10^5,10^6)$ and $0.5585$, $0.2221$, $0.2195$ on $[10^6,10^7)$. Since a term above the initial set is exactly an integer with one representation, on any range above the initial set
\[
\text{density}=w\times(\text{share `one' in the arc})+\frac{\text{new terms outside the arc}}{\text{length}},
\]
where $w$ is the arc's share of the integers of the range ($0.33300$ to $0.33337$ here). On the terms up to $10^7$ it is a count of the terms split in two: $702=690+12$ terms in $[10^3,10^4)$, $6\,757=6\,725+32$, $66\,499=66\,443+56$ and $666\,285=666\,181+104$ in the following decades, the second summand counting the new terms outside the arc. Without it, `density $=w\times$ the share one' falls short by $1.71$, $0.47$, $0.08$ and $0.02$ per cent. The identity holds at every frequency, but the split between its two summands in the last decade does not: within $\pm2\cdot10^{-10}$ of this $\theta$ the number of new terms outside the arc in $[10^6,10^7)$ ranges from $95$ to $278$. In this form the question of this note reads: why does the share of the integers of the arc with exactly one representation stay near $0.22$?

\subsection{Which initial term has phase near zero}
In every sequence $U(a,b)$ of Table~\ref{tab:zero} the strongest frequency lies near a fraction with denominator $a$ or $b$, so that one of the two initial terms has its phase near zero; this subsection says which term, and how near. For $U(a,b)$ with strongest frequency $\theta$ put $\delta=ab\,(\theta-k/a)$, where $k\le a/2$ is the positive integer for which $kb/a$ is nearest to $\frac12$ modulo $1$, when this is less than $1$ in absolute value, and otherwise $\delta=ab\,(\theta-k'/b)$ with $k'$ the integer nearest to $b\theta$; Table~\ref{tab:zero} gives $|\delta|$ for the two-term initial sets with $3\le a<b$, $31\le b\le60$, not periodic below $10^6$. In print, Ross's Table~2 shows the same at $a=3$: for $U(3,v)$, $v=4,5,7,8,10$, the wavelength $2\pi/\alpha$ (his $|\rho_{3,v}|$) is $2.84$, $3.13$, $2.90$, $3.09$, $2.93$, so that the term $3$ has phase near zero, and he writes, with a hedge, that these values ``look like they might alternate around and converge to some value close to 3'' \cite[Table~2]{Ross}. %

\begin{table}[htbp]
\centering
\begin{tabular}{lcc}
\toprule
the frequency lies within $|\delta|/(ab)$ of & sequences & $|\delta|$\\
\midrule
$k/a$: the term $a$ within $|\delta|/b$ of phase zero & $210$ & $0.191$--$0.272$\\
$k/b$: the term $b$ within $|\delta|/a$ of phase zero (the smallest such $a$ is $17$) & $70$ & $0.183$--$0.192$\\
\bottomrule
\end{tabular}
\caption{Of the $779$ sequences $U(a,b)$ with $a,b$ coprime, $3\le a<b$ and $31\le b\le60$, the $280$ that our program finds not periodic below $10^6$, by the fraction near their strongest frequency. The strongest frequency is the Fourier peak of the terms in $(H/10,H]$, with $H$ about $10^6$, sought in the band from $0.004$ to $\frac12$.}\label{tab:zero}
\end{table}

\section{The first terms}\label{sec:first}

From $\{1,2\}$, Wunderlich's recursion \eqref{eq:wrec} (the model) decreases, while the sequence, as far as computed, does not. In 1971 he started the model from smooth profiles on the integers below one hundred. One, $p(n)=0.26$, ``was chosen because there are 26 elements in $U$ which are less than 100'', and another, linear, has sum $26$ ``in order to emulate $U$'' \cite[p.~251]{W71a}; his $U$ is $U(1,2)$. From both the model decreases (Fig.~4 there, p.~252). Give it instead the terms themselves --- the $26$ terms of $U(1,2)$ below one hundred, $1,2,3,4,6,8,11,13,\dots,97,99$ --- and it levels off (Table~\ref{tab:first}), with its frequency $1.2\cdot10^{-5}$ from the sequence's own ($0.0012/L$, where $L=99$ is the largest of the terms). Started from the first $k$ terms for any other $k$ up to a hundred, it comes no closer; for $k$ from twenty-one to a hundred the median distance is $6.4\cdot10^{-5}$ (Section~S4). From these $26$ terms the model levels off at a density of $0.097$, against the sequence's density of about $0.074$ \cite[Table~1]{GM}. The model takes the sequence's frequency, not its density. The nearest work in print is by Gibbs \cite{Gibbs} and Funayama \cite[Section~5.1]{Fun2}, who feed an independence model the actual outliers but give it the frequency as input; here the model is given only the terms, not the frequency.

A random initial set here is $26$ numbers drawn from $1,\dots,100$, or $20$ drawn from $1,\dots,69$, the span of the first $20$ terms of $U(1,2)$. The drawn numbers are terms by declaration, every other integer up to the largest of them is not, and the rule acts only past the largest; such a set need not contain $1$ or $2$. For the model, the set fixes $p(n)$ on $1,\dots,100$ (or $1,\dots,69$), with $p(n)=1$ at the drawn numbers and $p(n)=0$ elsewhere, and the recursion acts only past that range. Of sixty random sets of $26$ numbers, forty-nine make the model decrease and eleven make it level off. The nearest frequency among these eleven is $7.7\cdot10^{-4}$ from the sequence's ($0.077/L$, with $L=100$, the range), more than sixty times farther than from the terms themselves. Both distances are inside the tolerance of $1/L$ within which a sequence is said to take a planted frequency (Section~\ref{sec:planted}), so the comparison is made at a finer scale than that tolerance. These sets of $26$ were run with a second program for the recursion, written separately from Wunderlich's text, which agrees with ours at the $26$ terms (Section~S4). That program reads `decreases' when both of the last two doublings to $2^{22}$ lie within ten per cent of the recursion's own decreasing curve, and `levels off' when the last factor is above $0.9$; on the $120$ sets the thresholds never decide, the factors being about $0.72$ or between $1.000$ and $1.002$. At twenty numbers it is the same: from the first $20$ terms the model levels off, and from fifty-seven of sixty random sets of $20$ it decreases (Table~S2). Started right past the largest drawn number instead of past the range, as the sequences are, the model decreases or levels off as before in $119$ of the $120$ sets. These are all sixty sets of $26$ and all but one of the sets of $20$. From that one set, the model started this way levels off.

The sequences grown by the rule from the sixty sets of $26$ all level off, the forty-nine included, and so do those from the sixty sets of $20$. On $(2^{21},2^{22}]$ their densities are $0.044$ to $0.141$, and over the last doubling the density of each of the $120$ changes by a factor of $0.994$ to $1.020$. Three of the $120$ sequences become periodic within the computed range (a period seen at least three times, over a tail of at least a thousand terms; one has a period of about a million integers, seen four times). The other $117$ show no period there (we searched every period up to a third of the computed terms), and they level off as the three do. The local exponent of each of the $120$ on the last doubling, $1+\log_2$ of its factor, is $0.992$ to $1.029$. With a start of only twenty to twenty-six numbers, where they stand decides whether the model follows the sequence, not whether the sequence grows linearly. From all $120$ random starts of this size that we tried, the sequence grows linearly, as far as computed.

\begin{table}[htbp]
\centering
\small
\begin{tabular}{>{\raggedright\arraybackslash}p{0.27\textwidth}>{\raggedright\arraybackslash}p{0.13\textwidth}>{\raggedright\arraybackslash}p{0.1\textwidth}>{\raggedright\arraybackslash}p{0.17\textwidth}ll}
\toprule
initial set, and what is run & fate & level & strongest frequency (strength) & distance to $\theta$ & times $L$\\
\midrule
Wunderlich's two smooth profiles below $100$; the model & curve & -- & -- & -- & --\\
first $10$ terms of $U(1,2)$ (span $18$); the model & curve & -- & no peak above the floor ($0.038$) & -- & --\\
first $26$, the terms below $100$ (span $99$); the model & levels off & $0.0974$ & $0.4092462$ ($0.852$) & $1.2\cdot10^{-5}$ & $0.0012$\\
$60$ random sets of $26$ numbers in $1,\dots,100$; the model & curve: $49$; levels off: $11$ & -- & nearest: $0.410025$ & $7.7\cdot10^{-4}$ & $0.077$\\
the same $60$ sets; the sequences grown by the rule & levels off: $60$ & $0.044$ to $0.141$ & -- & -- & --\\
\bottomrule
\end{tabular}
\caption{Wunderlich's recursion (the model) iterated from his profiles, from the first terms of $U(1,2)$ and from random sets of the same size, drawn from the same range, and the sequences grown by the rule from those sets. A run levels off when it falls by less than a tenth over the last doubling read, and its level is its density by doubling there. A run that does not level off decreases, and is marked `curve'. The random sets and the sequences are read on $(2^{21},2^{22}]$, the profiles as in Wunderlich's Fig.~4, and Table~S2 of the supplement gives the height of the rows from the first terms. The last column is the distance times the span $L$, that is, the distance in units of $1/L$; for the random sets, $L$ is the range, $100$. Started right past the largest drawn number of each set, the model decreases or levels off as in this row for each of the $60$ random sets of $26$ (see the text). The strength of the shuffled control is $0.037$ to $0.040$; where no peak stands above the floor, $0.038$ is the side lobe of zero frequency at the lowest frequency searched. $\theta=0.409258580317$ is the frequency of $U(1,2)$.}\label{tab:first}
\end{table}

The model, then, is not an explanation of the rule's linear growth: from most of these random sets it decreases while the sequences do not, and why the rule grows linearly from them is not addressed here. That the model levels off from the first $26$ terms narrows Question~\ref{q:escape} at $\{1,2\}$, by computation and not by proof.

\section{Two frequencies: the middle third becomes a diamond}\label{sec:diamond}

For $U(a,b)$ with $a,b$ odd and coprime and $9\le a<b\le30$, our earlier note measured two frequencies, one near a fraction $k/a$ and one near $k'/b$ \cite[\S4]{HF}. Place each term by both at once, at the point (phase at the first, phase at the second) of the two-dimensional torus $\R^2/\Z^2$, and let
\[
D=\{(x,y)\in\T^2:\ |x-\tfrac12|+|y-\tfrac12|<\tfrac13\}.
\]
Of the terms in $[10^6,10^7]$, $99.28$ per cent lie in $D$ for $U(9,17)$, $99.62$ per cent for $U(13,17)$ and $99.71$ per cent for $U(15,19)$; for a hundred random pairs of frequencies the mean share is $22.22$ to $22.23$ per cent in the three sequences (single pairs: $22.07$ to $22.40$), as for $2/9$ of the torus, and with the second phase permuted among the terms, which keeps both one-frequency profiles, it is $76.8$ to $78.9$ per cent (five draws for each sequence; the means are $78.1$, $76.9$ and $78.7$ per cent, and each standard deviation is below $0.1$ per cent). So the two phases are concentrated together, not only each in its own arc.

\begin{proposition}\label{prop:diamond}
$D$ is sum-free in $\T^2$, and its area is $2/9$.
\end{proposition}
\begin{proof}
$D$ is the open square with vertices $(\frac12\pm\frac13,\frac12)$ and $(\frac12,\frac12\pm\frac13)$, inside the unit square, so its area is $2\cdot(\frac13)^2$. If $u,v\in\R^2$ have $|u|_1,|v|_1<\frac13$, then $|u+v|_1<\frac23$, while every point of $(\frac12,\frac12)+\Z^2$ is at $\ell^1$-distance at least $1$ from $0$; so $(\frac12,\frac12)+u+(\frac12,\frac12)+v\equiv u+v$ is at $\ell^1$-distance more than $\frac13$ from $(\frac12,\frac12)+\Z^2$, that is, outside $D$.
\end{proof}

\begin{figure}[!tbp]
\centering
\includegraphics[width=0.7\textwidth]{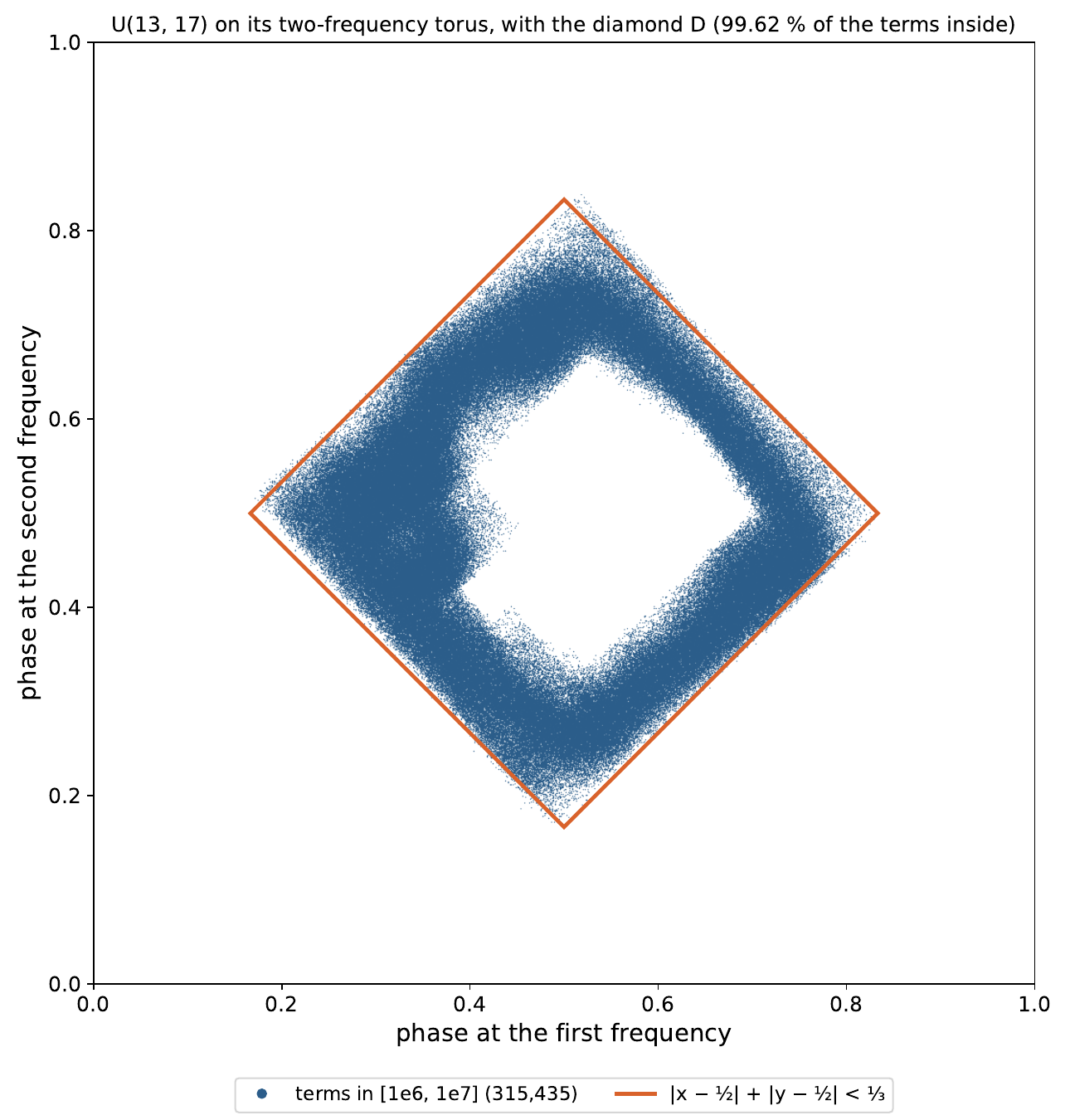}
\caption{$U(13,17)$ on its two-frequency torus, at the frequencies $0.3837046031$ and $0.1167724487$: its $315\,435$ terms in $[10^6,10^7]$, and the outline of $D$, of area $2/9$, in which all but $0.38$ per cent of them lie.}\label{fig:torus4}
\end{figure}

\begin{remark}\label{rem:boundary}
The closure of $D+D$ contains the whole boundary of $D$, whereas the closure of the sum set of the middle third meets the closed arc $[\frac13,\frac23]$ at its two endpoints only. Indeed $D+D$ is the union of the open $\ell^1$ balls of radius $\frac23$ about the points of $\Z^2$, and $D$ is the open $\ell^1$ ball of radius $\frac13$ about $(\frac12,\frac12)$, at $\ell^1$-distance exactly $1$ from the four points $(0,0)$, $(1,0)$, $(0,1)$, $(1,1)$; each side of $D$ lies on a side of the ball about one of them (the side $x+y=\frac23$, $\frac16\le x\le\frac12$, on that about $(0,0)$, and so on). The sum set of $(\frac13,\frac23)$ is the open arc $(-\frac13,\frac13)$, whose closure meets $[\frac13,\frac23]$ at $\frac13$ and $\frac23$ only.
\end{remark}

Measured with the same program on $[10^6,10^7]$, the share of the terms outside the sum-free set is ten to fifty times smaller with one frequency than with two: $0.014$ to $0.029$ per cent of the terms of the one-frequency sequences $U(7,15)$, $U(7,17)$ and $U(7,19)$ lie outside the middle third at their frequency, against $0.29$ to $0.72$ per cent of the terms of $U(9,17)$, $U(13,17)$ and $U(15,19)$ outside $D$ (computed; three sequences each, and no law is claimed). We claim no cause for this difference.

Steinerberger observed that $\cos(\alpha a_n)<0$ for all computed terms but four \cite{St}, and the terms of $U(1,2)$ lie, all but a thin set of outliers that is still growing at the heights computed (Section~\ref{sec:classical}), in the middle third, a sum-free subset of the circle (the histogram of \cite{St}; \cite{GM}); here they lie, up to $0.3$ to $0.7$ per cent, in a sum-free subset of the two-dimensional torus: the analogous statement one dimension up, with a larger share outside. Figure~\ref{fig:torus4} shows $U(13,17)$. The nearest two-frequency set in print is Ross's sum-free set $A_\alpha\cap A_\beta$ \cite[\S5.2.1]{Ross}, whose two phases each lie in their own middle third: its square, of area $1/9$, is inscribed in $D$. Funayama works with one frequency at each of fourteen of the twenty-three sequences of one of his families \cite[Lemma~7.6]{Fun16}. We do not claim that $D$ is the set of phases of the terms (some terms lie outside it at every initial set computed), that it is maximal, or that the frequencies exist.

\section{Runs in the initial set}\label{sec:runs}

This section treats one more feature of an initial set, runs of consecutive integers. It stands a little apart from the rest and can be read on its own.

A \emph{run} is a set $\{s,s+1,\dots,s+r-1\}$ of consecutive integers contained in a sequence; the \emph{run cut} at length $k$ of an initial set removes the $(k+1)$-th, $2(k+1)$-th, \dots\ element of each maximal run, so that no run is longer than $k$. What the run cut does to thick random initial sets, with its table and figure, is in the supplement (Section~S1).

What runs do provably is bound the density from above. The following uses the counting argument of a lemma that is in print: Hinman, Kuca, Schlesinger and Sheydvasser prove that if $a$ and $a+k$ are terms of $U(1,n)$ with $1\le k\le n$, then no integer of $[a+k+n,\,a+2n]$ is a term, because each has the two representations $(a+k)+(n+i)$ and $a+(n+k+i)$ \cite[Lemma~2.4, journal version]{HKSS} (we read it with $a>2n$, which makes the two representations distinct and each of distinct summands; the printed statement does not carry this condition, and at $a=1$, $k=1$ in $U(1,2)$ the integer $4=1+3$ is a term), and Funayama uses the same count for $U(1,2)$ \cite[Lemma~A]{Fun11}; for $U(1,2)$ the case $r=4$ implies the statement of Gibbs and McCranie quoted in Section~\ref{sec:prior} \cite[p.~1]{GM}. What we add is its form for a run in an arbitrary finite initial set, its sharpness, and for such sets the bound for a run not beginning at $1$ (supplement, Section~S1). We have not found these in the works we read (listed under `Code and data' at the end of the note).

\begin{proposition}[the run bound]\label{prop:run}
Let $B$ be a finite set of positive integers, let $A=U(B)$, and let $r\ge1$ be such that $1,2,\dots,r$ all belong to $A$. If $a<b<c$ are consecutive elements of $A$ with $a>r$ and $c>\max B$, then $c-a\ge r+1$. Consequently every set of $r+1$ consecutive integers greater than $\max(\max B,r)$ contains at most two elements of $A$, and the upper Banach density of $A$ is at most $2/(r+1)$.
\end{proposition}

\begin{proof}
Put $d=b-a$. If $d\ge r$, then $c-a>d\ge r$. Let $d\le r-1$ and $1\le i\le r-d$. The integer $b+i$ has the representations $b+i=i+b=(d+i)+a$, and $i<d+i\le r<a<b$, so the summands of each pair are distinct elements of $A$ and the two pairs differ. Hence no such $b+i$ with $b+i>\max B$ is an element of $A$; as $c>\max B$ is the next element after $b$, $c\ge b+r-d+1$, that is, $c-a\ge r+1$. If $r+1$ consecutive integers above $\max(\max B,r)$ contained three elements of $A$, the least of them and the next two elements of $A$ would contradict this. Put $y_0=\max(\max B,r)+1$; an interval of $T$ consecutive integers contains at most $y_0$ integers below $y_0$, and the rest is covered by $\lceil T/(r+1)\rceil$ sets of $r+1$ consecutive integers above $\max(\max B,r)$, so it contains at most $2\lceil T/(r+1)\rceil+y_0$ elements of $A$.
\end{proof}

The hypothesis $a>r$ is where the rule's requirement of distinct summands enters: it keeps $d+i$ and $a$ apart. Without it the bound fails: $4,6,8$ are consecutive terms of $U(1,2)$, which contains $1,2,3,4$, and span only $4$, since $8=2+6=4+4$ and $4+4$ is not a representation. Without $c>\max B$ the initial set itself can hold three consecutive integers, as $\{1,2,3,37,38,39\}$ does. For $U(1,2)$, where $r=4$, the proposition gives density at most $2/5$, weaker than the printed bounds $6/17$ \cite[Theorem~4.3]{HKSS} and $21/83$ \cite{Fun11}. We checked the proposition, with $r$ the longest run $1,\dots,r$, for all $2\,048$ initial sets $B\ni1$ in $[1,12]$ up to $400$, all $B\ni1$ in $[1,14]$ up to $700$, and $218$ further sets containing $1$ up to $6000$; in $U(1,2)$ up to $60\,000$ the least span of three consecutive terms from $6$ on is $5$, reached $652$ times, first at $(6,8,11)$. These computations are not used in the proofs.

\begin{proposition}[equality]\label{prop:equality}
Let $L\ge6$ and $M=L+1$. The terms of $U(\{1,\dots,L\})$ greater than $L$ are exactly the six terms $2M-4$, $2M-2$, $3M-4$, $3M-2$, $4M-4$, $4M-2$ and the terms $kM-3$ and $kM-2$ for every $k\ge5$. So the sequence has density $2/(L+1)$, and Proposition~\ref{prop:run} is attained for $r=L$.
\end{proposition}

The period $M=L+1$ is the first integer that the rule leaves out: $L+1=1+L=2+(L-1)$ has two representations. The proof is in the supplement (Section~S1). For $r=2,3,4$ the initial set $\{1,\dots,r\}$ gives $U(1,2)$ itself, and for $r=5$ the list does not hold (on the circle of $M=6$ places a sum of two late terms comes round onto a place of the terms themselves; the proof uses $L\ge6$ for exactly this).

\emph{Between one and $s$ representations.} Let the rule from $\{1,2\}$ admit $n\ge3$ when the number of its representations by earlier terms is between $1$ and $s$. For $s=2,3,4$ these sequences are A060470, A060471 and A060472 of the OEIS (H.~Bottomley, 2001) \cite{OEIS}, defined there by `$s$ or fewer' representations, which from $\{1,2\}$ gives the same terms as far as we checked ($10^4$); their periodic residues are stated there, with no proof in the record. For every $s$ from $2$ to $60$ the sequence is eventually periodic: this is certified by a finite check of an explicit certificate for each $s$, which proves it by Lemma~\ref{lem:cert} below; the certificates and the program that checks them are in the repository named under `Code and data' at the end of the note. Its density is $1/3$ when $3$ divides the period and slightly more otherwise ($20/59$ at $s=22$). With two or more representations allowed, for $s=2,\dots,60$ (certified), the sequence is eventually periodic, and from some point on its terms are exactly the integers whose phase, at a frequency $k/P$ with $P$ the period, lies in a discrete middle third, an interval of residues of the largest length a sum-free interval can have, $\lfloor(P+1)/3\rfloor$ (not unique when $3\mid P$); `exactly one' is the case of the family that is not known to be.

\begin{lemma}\label{lem:cert}
Let $s\ge1$, $P\ge1$ and $n_0\ge3$ be integers, $R$ a set of residues mod $P$, and $E\subseteq[1,n_0)$ a finite set with $1,2\in E$. Let $A=E\cup\{n\ge n_0:\ n\bmod P\in R\}$, let $r_A(n)$ be the number of pairs $a<b$ in $A$ with $a+b=n$, and let $N^*=\max\bigl(2(n_0+(s+1)P),\,2\max E+1,\,n_0+\max E+1\bigr)$. Suppose that (B) for every $3\le n<N^*$, $n\in A$ exactly when $1\le r_A(n)\le s$; and (C) for every residue $c$ mod $P$, with $S=\{x+y:\ x,y\in R\}$ (mod $P$, $x=y$ allowed) and $f(c)$ the number of $e\in E$ with $c-e\in R$: if $c\in R$, then $c\notin S$ and $1\le f(c)\le s$; if $c\notin R$, then $c\in S$, or $f(c)=0$, or $f(c)>s$. Then $A$ is the sequence of the rule `between $1$ and $s$' from $\{1,2\}$.
\end{lemma}
\begin{proof}
Let $n\ge N^*$ and let $c$ be its residue mod $P$. If $c=x+y$ with $x,y\in R$, each of the $s+1$ integers $a\in[n_0,n_0+(s+1)P)$ with $a\equiv x$ gives a pair $a<n-a$ in $A$, since $a<n/2$ and $n-a\equiv y$; so $r_A(n)\ge s+1$. If $c\notin S$, no pair has both members at least $n_0$, none has both in $E$ since $n>2\max E$, and for $e\in E$ the integer $n-e>n_0$ lies in $A$ exactly when $c-e\in R$; so $r_A(n)=f(c)$. By (C), for $n\ge N^*$, $n\in A$ exactly when $1\le r_A(n)\le s$, and by (B) the same holds for $3\le n<N^*$. As $r_A(n)$ depends only on $A\cap[1,n)$ and $A\cap[1,2]=\{1,2\}$, induction on $n$ shows that $A$ is the sequence.
\end{proof}

\FloatBarrier
\section{What is proved and what is computed}\label{sec:proved}

Table~\ref{tab:status} lists the main statements of the note with their status.

\begin{table}[htbp]
\centering
\small
\begin{tabular}{>{\raggedright\arraybackslash}p{0.66\textwidth}ll}
\toprule
claim & status & section\\
\midrule
an open arc is sum-free iff $\|c\|\ge3w/2$; the strip of one outlier & proved & \ref{sec:torus}\\
twenty-three decreasing sequences, computed up to $2^{29}$ or a time limit (one to $2^{30}$), follow one curve & computed & \ref{sec:regimes}\\
six decreasing sequences follow Wunderlich's recursion iterated from their own initial sets ($0.984$ to $1.019$ from $2^{20}$ or $2^{21}$ to $2^{23}$) & computed & \ref{sec:regimes}\\
the closure of the model gives the density of the sequence computed to $2^{30}$ to within one per cent from $2^{21}$ on & heuristic & \ref{sec:regimes}\\
the expansion to the next order of the recursion's count of terms, from $p(1)=p(2)=1$ & \begin{tabular}[t]{@{}l@{}}proved, computer-\\assisted, in the\\ supplement's\\ folder, read\\ blind twice (derived\\ heuristically in S2);\\ not used in this note\end{tabular} & \ref{sec:regimes}\\
a tilt opposite zero gives positive density at $\theta_0$ ($12$ of $12$ at two frequencies and two strengths; $30$ of $30$ at ten further frequencies); the other sign, $1$ of $42$ (at $0.74/L$; the first sign within $0.07/L$) & computed & \ref{sec:planted}\\
the recursion \eqref{eq:wrec} from the same tilted initial sets makes the same switch ($12$ of $12$ each way) & computed & \ref{sec:recursion}\\
from a smooth tilted profile the recursion switches only opposite zero and only above a strength that falls with $L$ (three lengths) & computed & \ref{sec:recursion}\\
the sequences level off or leave the curve where the recursion from the same set stays on it: at $L=2000$, $a=0.30$ (six of six level off, against none) and at a low frequency (eight of fifteen: five level off and three leave the curve without levelling off) & computed & \ref{sec:recursion}\\
why the sign of the tilt decides & heuristic & \ref{sec:planted}\\
eight of twenty-eight sequences leave the decreasing curve unaided (two of them were never within $3$ per cent of the curve before their departure), each at one frequency & computed & \ref{sec:leave}\\
the run bound and its equality case (the proof of the latter in the supplement) & proved & \ref{sec:runs}\\
between one and $s$ representations: eventually periodic for $s=2,\dots,60$ & certified by a finite check & \ref{sec:runs}\\
the split of $U(1,2)$ by decade to $10^7$ and its identity & computed & \ref{sec:small}\\
the frequency of $U(a,b)$ near $k/a$ or $k/b$ (Table~\ref{tab:zero}) & computed & \ref{sec:small}\\
the recursion from the first $26$ terms of $U(1,2)$: level, $1.2\cdot10^{-5}$ from $\theta$, no length up to $100$ closer; on the curve from $49$ of $60$ random sets of $26$ and $57$ of $60$ of $20$ & computed & \ref{sec:first}, S4\\
the sequences from $120$ random short starts ($60$ of $26$ numbers in $1,\dots,100$, $60$ of $20$ in $1,\dots,69$) level off at $2^{22}$ ($3$ periodic, $117$ with no period found) & computed & \ref{sec:first}\\
$D$ is sum-free, of area $2/9$, and its sum set closes on its boundary & proved & \ref{sec:diamond}\\
all but $0.3$ to $0.7$ per cent of the terms in $[10^6,10^7]$ of three $U(a,b)$ lie in $D$ & computed & \ref{sec:diamond}\\
for an initial set of at least two elements, if from some point on every term has its smaller summand in a fixed finite set (as when only finitely many terms lie outside a sum-free arc), the lower density is positive & proved & \ref{sec:why}\\
positive density, once present, sustains itself & heuristic & \ref{sec:why}\\
positive upper density forces a nonzero frequency & proved in \cite{HF} & \ref{sec:intro}\\
the decrease is permanent; why $\{1,2\}$ has its frequency and its density & open & \ref{sec:conclusion}\\
\bottomrule
\end{tabular}
\caption{The main statements of the note and their status.}\label{tab:status}
\end{table}

\emph{Not proved.} We do not prove that the density of any sequence of the rule from an initial set of at least two elements tends to zero, and state no conjecture that it does. The closure of Section~\ref{sec:regimes} is heuristic, and we claim no rate for any sequence; nor that every initial set falls into one of the two regimes; nor why $\{1,2\}$ has positive density, beyond the fact, from print, that its number of terms up to $N$ stays near $0.074\,N$ for $N=10^6,\dots,10^{12}$ \cite[Table~1]{GM}.

\clearpage
\section{Conclusion}\label{sec:conclusion}

\emph{Linear growth is not automatic for Ulam's rule, and it can be switched on.} Take a thick random initial set and tilt it strongly at a chosen frequency, towards the middle third of the circle, which is a sum-free arc. The sequence levels off and takes that frequency: all forty-two did, at the heights computed. Tilt the set the other way, and one of forty-two does. The 1971 model, run from twenty-four of the same sets, switches too. From all twelve tilted towards the arc it levels off and takes the frequency; from all twelve tilted the other way it follows the decreasing curve. So the model is not simply wrong: in our runs it has both regimes. This is computed, not proved.

\emph{There is an elementary reason to expect this.} An integer on a sum-free arc is not a sum of two terms on that arc: each of its representations uses a term outside. If such terms are few, so are the representations, and exactly one is no longer rare. When only finitely many terms lie outside the arc, this is proved: the gaps are bounded and the lower density is positive (Section~\ref{sec:why}). When they are merely rare, it is a heuristic.

\emph{Without a tilt the density often falls.} From thick random initial sets it decreases in twenty-three sequences of sixty-four. All twenty-three follow one curve, the one the 1971 model describes (Section~\ref{sec:regimes}). This is as far as computed: for no initial set of two or more elements is the density proved to tend to zero.

\emph{On short initial sets the model's failure is not the sequence's.} We took $120$ random sets of twenty or twenty-six numbers, declared as terms. The sequences from all $120$ grow linearly, as far as computed; the model decreases from most of them. In these runs, with a start of only twenty to twenty-six numbers, where those numbers stand decides whether the model follows the sequence, not whether the sequence grows linearly.

\emph{What is open.} Four questions follow, from the general to the one this note began with.

\begin{question}\label{q:permanent}
\emph{Can a sequence of Ulam's rule thin out for ever?} Is the decrease permanent for any finite initial set of at least two elements: is there one whose density by doubling tends to zero?
\end{question}
The evidence so far is in Section~\ref{sec:leave}. Of the unaided departures, three of the twenty-three sequences of Section~\ref{sec:leave} still on the curve left at $2^{27}$ and none at $2^{28}$ or $2^{29}$; no trend is read from twenty sequences. Each departure is preceded by a low frequency that fails to fade.

\begin{question}\label{q:threshold}
\emph{Does the tilt at which the model switches, from a smooth profile, shrink to zero as the initial set grows longer?} Does the least strength of the tilt at which the recursion from a smooth tilted profile switches tend to zero as $L\to\infty$?
\end{question}
An initial set tilted strongly enough (Table~\ref{tab:dose}) towards a sum-free arc of a chosen frequency takes up that frequency. We have no law for the tilt needed. A fall with $L$ of the tilt needed is seen only in the recursion (Section~\ref{sec:recursion}).

\begin{question}\label{q:random}
\emph{Is a thick random initial set bound to thin out, and does a tilt opposite zero save it, at the frequency of the tilt?} Fix $0<p<1$, $0<a\le1$ with $p(1+a)\le1$, and a frequency $0<\theta_0\le\frac12$. Let $B_L\subset[1,L]$ contain each integer independently with probability $p$, and let $B_L^{-}\subset[1,L]$ contain $n$ independently with probability $p\,(1-a\cos2\pi\theta_0n)$. As $L\to\infty$: (a) does the probability that $U(B_L)$ has positive upper density tend to $0$? (b) is there a function $H(L)$ such that, for every $\varepsilon>0$, the probability of the following event tends to $1$: $U(B_L^{-})$ has positive lower density, and the frequency in $[\theta_0/2,\frac12]$ at which its terms in $(H(L),2H(L)]$ are strongest (the least such frequency, if there are several) lies within $\varepsilon$ of $\theta_0$?
\end{question}
The computations of Sections~\ref{sec:regimes} and~\ref{sec:planted} are at $L\le8000$ and do not decide either part. In them, of the twenty-one untilted sets at each length, none follows the decreasing curve at $L=500$, nine at $L=2000$ and thirteen at $L=8000$ (Table~\ref{tab:regimes}).

\begin{question}\label{q:escape}
\emph{Why does the rule find the level regime where its own model does not?} Why does the rule take the positive-density solution where the recursion \eqref{eq:wrec} from the same initial set does not --- at weaker tilts, at a low frequency (Table~\ref{tab:recursion}) and, most of all, at $\{1,2\}$?
\end{question}
At $\{1,2\}$, Section~\ref{sec:first} narrows it: given the first $26$ terms, the recursion levels off as the rule does. From most random sets of that size it still does not, while the rule does. In the form of the identity of Section~\ref{sec:classical}, the question of this note reads: why does the share of the integers of the arc with exactly one representation stay near $0.22$?

\filbreak
{\interlinepenalty=10000 The question this note began with turns round. One half of the picture is proved, and in it the frequency follows from the growth: a positive density forces a frequency (Section~\ref{sec:question}). In these computations it runs the other way: the frequency is put in first, by a strong tilt, and the density levels off. We read the hidden frequency of $U(1,2)$ and its linear growth as one phenomenon. This is a reading of computations, not a theorem: into $U(1,2)$ itself we put nothing, and its linear growth is not proved. On this reading the problem is a different one. It is no longer only why $U(1,2)$ grows linearly. It is why $\{1,2\}$ and other small initial sets lean towards such an arc, why the terms outside it stay rare, and whether they ever stop appearing. A strong tilt built a sequence that levels off at a chosen frequency, forty-two times out of forty-two. The one that builds itself from $1$ and $2$ we cannot explain.\par}

\section*{Code and data}\label{sec:code}
The programs behind the computations, tables and figures of this note, the stored outputs from which its numbers are read, and the commands that reproduce them --- in full, or in a reduced form where the full run takes hours --- are at \url{https://github.com/whyitholds/ulam-linear-growth}.

\emph{What we read.} The statements of Section~\ref{sec:prior} on what is in print are statements about what we read: Kravitz \cite{Kr}, Finch \cite{Finch1991,F92a,F92b}, Cassaigne and Finch \cite{CF}, Schmerl and Spiegel \cite{SS}, Gibbs and McCranie \cite{GM} and both papers of Wunderlich, \cite{W71a} (pp.~249--257) and \cite{W71b} (pp.~217--224), whole; Queneau \cite{Queneau1972} (\S0, \S5), Kravitz and Steinerberger \cite{KS} (\S2.1, \S3.4, \S5), Ross \cite{Ross} (\S3, \S7, \S8.2, Theorem~5.2), \cite{HKSS} (Theorem~1.3, Theorem~4.2, Corollary~4.2, Theorem~4.3; Lemma~2.4 of the journal version), Kuca \cite{Ku} (abstract, \S1, \S7.2), Steinerberger \cite{St} (p.~1, \S2.2), Chojecki \cite{Ch2} (the abstract, \S1, \S2 to Theorem~2.5, and \S9, item~2), Gibbs \cite{Gibbs} (whole), Bennett \cite{Be} (abstract, \S1), {\L}uczak and Schoen \cite{LS} (pp.~225--229), Guy \cite{Guy} (\S\S C4, C9, E28, E32) and Funayama \cite{Fun2} (\S5.1), \cite{Fun3} (\S\S1, 3 with Table~1, 5--7), \cite{Fun12} (abstract, \S7), \cite{Fun13} (abstract, Definition~2.3, Lemma~2.4, Corollary~4.8, Remark~6.14) and \cite{Fun15} (\S1, Definition~1, \S12) in the parts named, and Funayama \cite{Fun1}, \cite{Fun11} and \cite{Fun16} (version~2) whole. We have not read Muller's thesis \cite{Muller}, Agama's papers on the density of $U(1,2)$ beyond the introduction and references of arXiv:2007.02697, the paper of Cl\'ement and Steinerberger on gaps, Sheydvasser's surveys, the figures of Ross's online notes \cite{RossN} (judged by their captions; the images are not held), Funayama's other preprints (searched by keyword only), the proofs of \cite{Be}, or the threshold of Balogh, Morris and Samotij that \cite{Be} quotes, and our search covers only the texts we hold.

\section*{How this note was made, and the use of AI tools}
This note was not made in the usual way. The direction, the judgement and the central representation are a person's; the mathematics is the work of language models. This section says where the line between the two runs, and how the result was checked.

\emph{The author's part.} The work was a dialogue. I asked, proposed ideas and set tasks; the models answered, computed and proved; I examined the results and decided the next step. The summand torus of Section~\ref{sec:torus} is my representation. So is the idea that runs of consecutive integers in the initial set switch off clusters of possible terms, which the supplement tests (Section~S1). So is the rule with between one and $s$ representations (Section~\ref{sec:runs}; for $s=2,3,4$ its sequences are in the OEIS). What the results mean, and how the note tells them, was mine to decide: I chose the results, and agreed the central claims and their limits before the text was written. The abstract, the introduction and the conclusion are the core of that. The models wrote them from what I said, first in my own language, and revised them on my marks until they said what I meant; I read and approved their final English.

\emph{The models' part.} I did not write the mathematical part of this note. Throughout, I read its results and not its proofs. Apart from the three things named below, the computations, the programs, the proofs and their exposition were produced by Anthropic's Claude models (Opus and Fable, 2026 versions) on the tasks I set. The decrease from thick random initial sets was found, and the run bound stated, by a model. The models proposed ideas as well, and I decided which of them to follow. Two things were produced by OpenAI's GPT-6 in my dialogue with it: the expansion of the count in Section~\ref{sec:regimes}, and the general form of the argument that opens Section~\ref{sec:why}. The computer-assisted proof in the supplement was produced by the same model, working as a coding agent (Codex) on a task set to it under my direction.

\emph{The checking does not rest on my reading.} My task in the mathematical part was a different one: to bring the risk of an error in it to a minimum by the way the work is organised, and to understand what had been found. The checking itself was done by models. The proved statements, and the whole note in its earlier versions, were read blind by fresh model readers in copies that carried a planted error, a read counting only when the error was found. The introduction and the conclusion, rewritten for this version, were checked sentence by sentence against the record by fresh model readers. The numbers computed for this note were checked against the stored outputs of the programs that produced them. The record of these reads and checks, and of what they changed, is in the repository.

\emph{Responsibility.} I take full responsibility for the content of this note. No AI tool is an author.

\bibliographystyle{amsplain}

\begin{thebibliography}{99}

\bibitem{Be}
P.~Bennett, \emph{The sum-free process}, arXiv:1502.01644, version~2 (2019).

\bibitem{CE96}
N.~J. Calkin and P.~Erd\H{o}s, \emph{On a class of aperiodic sum-free sets}, Math. Proc. Cambridge Philos. Soc. \textbf{120} (1996), 1--5.

\bibitem{CF}
J.~Cassaigne and S.~R. Finch, \emph{A class of $1$-additive sequences and quadratic recurrences}, Experiment. Math. \textbf{4} (1995), no.~1, 49--60.

\bibitem{Ch2}
P.~Chojecki, \emph{A toral packet for the Ulam sequence $U(1,2)$: sum-free cores, phase laws, and spectral trapping}, preprint, ulam.ai, 20 March 2026.

\bibitem{Finch1991}
S.~R. Finch, \emph{Conjectures about $s$-additive sequences}, Fibonacci Quart. \textbf{29} (1991), 209--214.

\bibitem{F92a}
\bysame, \emph{On the regularity of certain $1$-additive sequences}, J. Combin. Theory Ser. A \textbf{60} (1992), 123--130.

\bibitem{F92b}
\bysame, \emph{Patterns in $1$-additive sequences}, Experiment. Math. \textbf{1} (1992), 57--63.

\bibitem{Fun1}
S.~Funayama, \emph{A criterion for sign alternation along parent chains in Ulam sequences}, preprint, Zenodo, 2026, \url{https://doi.org/10.5281/zenodo.23864663}.

\bibitem{Fun2}
\bysame, \emph{Diffraction of the Ulam sequence: covariances and outliers}, preprint, Zenodo, 2026, \url{https://doi.org/10.5281/zenodo.23864874}.

\bibitem{Fun3}
\bysame, \emph{Truncated Ulam sequences and the question of eventual periodicity}, preprint, version~2, Zenodo, 2026, \url{https://doi.org/10.5281/zenodo.24532564}.

\bibitem{Fun11}
\bysame, \emph{The upper density of the Ulam sequence is at most 21/83}, preprint, Zenodo, 2026, \url{https://doi.org/10.5281/zenodo.24475187}.

\bibitem{Fun12}
\bysame, \emph{An Ulam-type sequence with a quadratic irrational frequency and exactly 21 outliers}, preprint, Zenodo, 2026, \url{https://doi.org/10.5281/zenodo.24475235}.

\bibitem{Fun13}
\bysame, \emph{If the Ulam sequence had finitely many outliers: bounded type, staircase windows, and clock worlds}, preprint, Zenodo, 2026, \url{https://doi.org/10.5281/zenodo.24475396}.

\bibitem{Fun15}
\bysame, \emph{Irregular $(1,2)$-additive sequences with bounded differences}, preprint, Zenodo, 2026, \url{https://doi.org/10.5281/zenodo.24475487}.

\bibitem{Fun16}
\bysame, \emph{The frequency of the Ulam sequence and arc crystals from its initial terms}, preprint, version~2, Zenodo, 2026, \url{https://doi.org/10.5281/zenodo.24523301}.

\bibitem{Gibbs}
P.~Gibbs, \emph{A conjecture for Ulam sequences}, viXra:1508.0045, version~2 (2015).

\bibitem{GM}
P.~Gibbs and J.~McCranie, \emph{The Ulam numbers up to one trillion}, viXra:1711.0134, version~2 (2017).

\bibitem{Guy}
R.~K. Guy, \emph{Unsolved problems in number theory}, 3rd ed., Springer, New York, 2004.

\bibitem{HKSS}
J.~Hinman, B.~Kuca, A.~Schlesinger, and A.~Sheydvasser, \emph{Rigidity of Ulam sets and sequences}, Involve \textbf{12} (2019), no.~3, 521--539; the cited bounds appear, as Theorem~4.2 and Theorem~4.3, in the authors' preprint \emph{The unreasonable rigidity of Ulam sets}, arXiv:1711.00145, version~1 (2017), and the counting lemma as Lemma~2.4 of the journal version.


\bibitem{Kr}
N.~Kravitz, \emph{The Ulam sequence grows subexponentially}, arXiv:2611.17584, version~1 (2026).

\bibitem{KS}
N.~Kravitz and S.~Steinerberger, \emph{Ulam sequences and Ulam sets}, arXiv:1705.01883, version~3 (2018).

\bibitem{Ku}
B.~Kuca, \emph{Structures in additive sequences}, arXiv:1804.09594, version~1 (2018).

\bibitem{LS}
T.~{\L}uczak and T.~Schoen, \emph{On the maximal density of sum-free sets}, Acta Arith. \textbf{95} (2000), 225--229.

\bibitem{Muller}
P.~N. Muller, \emph{On properties of unique summation sequences}, Master's thesis, State University of New York at Buffalo, 1966; not seen by us.

\bibitem{OEIS}
OEIS Foundation, \emph{The On-Line Encyclopedia of Integer Sequences}, sequence A002858 and sequences A060470, A060471 and A060472 (the last three contributed by H.~Bottomley, 2001), \url{https://oeis.org}.

\bibitem{Queneau1972}
R.~Queneau, \emph{Sur les suites $s$-additives}, J. Combin. Theory Ser. A \textbf{12} (1972), 31--71.

\bibitem{Ross}
D.~Ross, \emph{The Ulam sequence and related phenomena}, PhD thesis, University of Wisconsin--Madison, 2016.

\bibitem{RossN}
\bysame, \emph{wip-ulam}, online notes and code (README), GitHub repository \url{daniel3735928559/wip-ulam}.

\bibitem{SS}
J.~Schmerl and E.~Spiegel, \emph{The regularity of some $1$-additive sequences}, J. Combin. Theory Ser. A \textbf{66} (1994), 172--175.

\bibitem{HF}
A.~Shostka, \emph{Ulam sequences of positive upper density have a hidden frequency on average}, preprint, 3 December 2026, \url{https://github.com/whyitholds/ulam-hidden-frequency}, doi:10.5281/zenodo.24785295.

\bibitem{St}
S.~Steinerberger, \emph{A hidden signal in the Ulam sequence}, Experimental Mathematics \textbf{26} (2017), no.~4, 460--467; cited here from arXiv:1507.00267, version~6.

\bibitem{Ulam1964}
S.~M. Ulam, \emph{Problems in modern mathematics}, Science Editions, Wiley, New York, 1964.

\bibitem{W71a}
M.~C. Wunderlich, \emph{The improbable behaviour of Ulam's summation sequence}, in: Computers in Number Theory (A.~O.~L. Atkin and B.~J. Birch, eds.), Academic Press, London, 1971, pp.~249--257.

\bibitem{W71b}
\bysame, \emph{The use of bit and byte manipulation in computing summation sequences}, BIT \textbf{11} (1971), 217--224.

\end{thebibliography}
{\small
\providecommand{\bysame}{\leavevmode\hbox to3em{\hrulefill}\thinspace}

}

\end{document}